\documentclass[12pt]{amsart}
\usepackage{amsmath,amssymb,amsfonts,amsthm}
\usepackage{mathrsfs}
\usepackage{amstext}
\usepackage{color}
\usepackage{graphicx}

\usepackage[cmtip,all]{xy}
\usepackage{CJK}

\newtheorem{theorem}{Theorem}[section]
\newtheorem{lemma}[theorem]{Lemma}

\newtheorem{corollary}[theorem]{Corollary}
\theoremstyle{definition}

\theoremstyle{remark}
\newtheorem{remark}[theorem]{Remark}

\usepackage{xcolor}
\definecolor{darkblue}{rgb}{0,0,0.75}
\definecolor{darkred}{rgb}{0.75,0,0}

\numberwithin{equation}{section}

\usepackage{hyperref}
\hypersetup{
	colorlinks=false,
	linkbordercolor={1 0 0},
	citebordercolor={0 1 0},
	pdfborder={0 0 1}}

\begin{document}
\title[Singular Trudinger-Moser inequality on bounded intervals]{Singular fractional Trudinger-Moser inequality on bounded intervals and the existence of extremals}
\author{Yucong Guo}
\address{College of Science, Beijing Forestry University, Beijing 100083, P. R. China}
\email{ycguo314@bjfu.edu.cn}
\author{Xumin Wang*}
\address{College of Science, Beijing Forestry University, Beijing 100083, P. R. China}
\email{xmwang@bjfu.edu.cn}
\thanks{The second author's research was supported by the National Natural Science Foundation of China (No.12101050).}

\begin{abstract}
In this paper, we establish the singular fractional Trudinger-Moser inequality and investigate the existence of  extremals in dimension one. Let $I\subset\mathbb{R}$ be a bounded interval containing the origin  and $\lambda_1(I)$ denote the first eigenvalue of $(-\Delta)^{\frac{1}{2}}$ with Dirichlet boundary.
For any $0<\beta<1$ and $0 \leq \alpha<\lambda_1(I)$, we prove that the following inequality holds:
\begin{equation*}
\sup _{u \in W_0^{\frac{1}{2}, 2}(I),\|(-\Delta)^{\frac{1}{4}} u\|_2^2-\alpha\|u\|_2^2 \leq 1} \int_I \frac{e^{\pi(1-\beta) u^2 }}{|x|^\beta}d x<+\infty.
\end{equation*}
Furthermore, we show that the supremum is attained through a delicate blow-up analysis.

We identify the blow-up profile by using the classification results for nonlocal Liouville equations and derive a sharp upper bound for the functional under the blow-up assumption by combining harmonic extensions, truncation arguments and capacity estimates.
This result extends the findings in Chen et al. [Adv. Nonlinear Stud., 2023] into the weighted version.

\end{abstract}
\maketitle
\section{Introduction}
Denote $\Omega$ as an open and bounded domain in $\mathbb{R}^n$. The classical Sobolev embedding shows that
$W_{0}^{1,p}\left( \Omega\right) \hookrightarrow L^{q}\left(\Omega\right)$ is continuous for $1\leq q\leq \frac{np}{n-p}$ when $1\leq p<n$.
However, $W^{1,{p}}_0(\Omega)\nsubseteq L^\infty(\Omega)$ when $p=n$.
In this critical case, the optimal imbedding is the Trudinger-Moser inequality, which was established independently by Trudinger \cite{trudinger}, Yudovich \cite{Yudovich} and Pohozaev \cite{Pohozaev}.
Afterthat, Moser \cite{Moser} sharpened the exponent $\alpha_{n}=n\omega_{n-1}^{\frac{1}{n-1}}$, where $\omega_{n-1}$ denotes the area of the unit sphere in $\mathbb{R}^{n}$. We state the Trudinger-Moser inequality as follows.

\noindent\textbf{Theorem A.}(\cite{Moser})
For any $\alpha\leq\alpha_{n}=n\omega_{n-1}^{\frac{1}{n-1}}$, there exists a constant $C>0$ such that for any $u\in  W_{0}^{1,n}(\Omega)$, the following inequality holds
\begin{equation*}
\underset{\left\Vert \nabla u\right\Vert _{L^n\left(\Omega\right)}\leq 1}
{\sup}\int_{\Omega }\exp({\alpha\left\vert u\right\vert^{\frac{n}{n-1}}})dx<+\infty.
\end{equation*}

For the Trudinger-Moser inequalities on the whole space, a seminal work was proved by Adachi and Tanaka \cite{Adachi-Tanaka} in 2000.
They established a scale-invariant Trudinger-Moser inequality and determined the range of its optimal exponents.
In 2005, Ruf \cite{ruf} proved that the Trudinger-Moser inequality holds at the critical exponent \(\alpha_2=4\pi\) on every domain $\Omega\subseteq\mathbb{R}^2$ for all $u\in W_{0}^{1,2}(\Omega)$ satisfying $\int_\Omega (|\nabla u|^2+|u|^2)\,dx\leq 1$.
This extends Moser's result to the entire space $\mathbb{R}^2$.
Later, Li and Ruf \cite{liruf} extended this inequality into the dimension $n\geq3$.

A natural question concerning the Trudinger-Moser inequality is the existence of extremal functions.
The earlier study of extremals can date back to Carleson and Chang's work in \cite{CC}. They established the existence of extremals for the Trudinger-Moser inequality in the unit ball of $\mathbb{R}^n$ ($n\geq 2$) by applying the rearrangement and ODE technique. Later, this result was extended by Flucher \cite{Flucher} to any bounded domain in ${\mathbb{R}}^2$. Lin \cite{Lin} extended this result to any bounded domain in ${\mathbb{R}}^n$ ($n\geq 3$).

Since Trudinger-Moser inequalities have many applications
in analysis, partial differential equations and geometry, these inequalities have been generalized into various forms.
For example, Adimurthi and Sandeep \cite{A-S} established a singular Trudinger-Moser inequality by employing a rearrangement argument and a change of variables. Specifically, for any bounded domain $\Omega$ and $0\leq\beta<n$, they proved that
\begin{equation*}
\sup_{u\in W_0^{1,n}(\Omega),\|\nabla u\|_{L^n(\Omega)}\leq 1}\int_{\Omega}\frac{\exp(\alpha_n(1-\frac{\beta}{n})|u|^{\frac{n}{n-1}})}{|x|^\beta}dx\leq C_{n,\beta,\Omega} .
\end{equation*}

For the weighted Trudinger-Moser inequalities on $\mathbb{R}^n$, we refer to Lam and Lu \cite{lulam}, who developed a
new approach to deal with it. This approach can be applied in geometric settings where standard symmetrization arguments
are not applicable, including the Heisenberg group \cite{lulamam} and hyperbolic spaces \cite{LT13}.
For related results, we refer to Cohn and Lu \cite{Cohn-Lu} and Dong and Yang \cite{Dong-Yang-Acta}.

Now, we recall a famous concentration-compactness principle, which has played a crucial role in improving Trudinger-Moser  inequality and proving the existence of extremals. This principle  was firstly established by  Lions in \cite{PL} and then sharpened by Cerny et al. in \cite{CAH}.

\noindent\textbf{Theorem B.}(\cite{CAH})
Let $\{u_k\}$ be a sequence in $W_0^{1,n}(\Omega)$ such that $\|\nabla u_k\|_n\le 1$ and $u_k\rightharpoonup u_0\neq 0$ in $W_0^{1,n}(\Omega)$.
Set
$$p_n=\begin{cases}
\bigl(1-\|\nabla u_0\|_n^n\bigr)^{\frac{-1}{n-1}},
& \|\nabla u_0\|_n<1,\\+\infty, & \|\nabla u_0\|_n=1.
\end{cases}
$$
Then, for every $0<p<p_n$, we have
$$\limsup\limits_{k\rightarrow\infty} \int_{\Omega} \exp \left(\alpha_{n} p\left|u_{k}\right|^{ \frac{n}{n-1}}\right) d x<\infty.$$

By combining the concentration-compactness principle with blow-up analysis, Adimurthi and Druet \cite{Ad} established an improved Trudinger-Moser inequality involving the $L^{2}$ norm on bounded domains in $\mathbb{R}^2$. Let $\lambda_1(\Omega)$ denote the first eigenvalue of the Laplacian operator with respect to Dirichlet boundary condition.
For any $0\leq \alpha<\lambda_{1}(\Omega) $, they proved the following inequality holds:
$$\sup _{u \in W_{0}^{1,2}(\Omega),\|\nabla u\|_{2} \leqslant 1} \int_{\Omega} e^{4 \pi u^{2}\left(1+\alpha \|u\|_{2}^{2}\right)} \mathrm{d} x<+\infty.$$
This result was extended to higher dimensions or the whole space in \cite{LZ-JDE},  \cite{Wang-Chen-2021}, and \cite{yang2006}.

There also exists other improved Trudinger-Moser inequalities.
Involving the Hardy term,  Wang and Ye \cite{Wang-Ye} established the Hardy-Trudinger-Moser inequality on the unit ball in $\mathbb{R}^{2}$, they also prove the existence of extremals by blow-up analysis.
In \cite{LY2016}, Lu and Yang gave a rearrangement-free proof of a strengthened Trudinger-Moser inequality on the hyperbolic plane and confirmed the Hardy-Trudinger-Moser inequality holds for any bounded and convex domain in $\mathbb{R}^{2}$ via the Riemann mapping theorem.
For the higher-order Hardy-Adams inequalities, we refer to \cite{LLY2018}, \cite{LLY2020},  and \cite{LY-Adv}.
In the work \cite{Tin-2014}, Tintarev refined the Hardy-type Trudinger-Moser inequality  by considering a class of positive potentials $V(x)>0$.

Since the preceding results all focus on the case $n \geq 2$, a natural question is whether a Trudinger-Moser type inequality still holds for
$n = 1$. In response to this issue, there are some results on the line $\mathbb{R}$ in recent years.
For reader's convenience, we first recall the definitions of the fractional Laplacian and the fractional Sobolev space.
Denote by $\mathcal{S}\left(\mathbb{R}^n\right)$ the Schwartz space and
by $\mathcal{F}$ and $\mathcal{F}^{-1}$ the Fourier transform and inverse Fourier transform, respectively.
For any $s \in(0,1)$ and $\varphi \in \mathcal{S}\left(\mathbb{R}^n\right)$, the fractional Laplacian $(-\Delta)^s \varphi$ is given by:
$$(-\Delta)^s \varphi(x)=\mathcal{F}^{-1}\left(|\xi|^{2 s} \mathcal{F} \varphi(\xi)\right)(x).$$
Setting
$$L_{\mathrm{s}}\left(\mathbb{R}^n\right)=\left\{u \in L_{\mathrm{loc}}^1\left(\mathbb{R}^n\right): \int_{\mathbb{R}^n} \frac{|u|}{1+|x|^{n+2 s}} \mathrm{~d} x<+\infty\right\},$$
the fractional operator $(-\Delta)^s$ can be defined for $u \in L_s\left(\mathbb{R}^n\right) \cap \mathcal{S}^{\prime}\left(\mathbb{R}^n\right)$ by
$$\left\langle\varphi,(-\Delta)^s u\right\rangle=\left\langle(-\Delta)^s \varphi, u\right\rangle.$$
For $s\in(0,+\infty)$ and $1\leq p<+\infty$, define the fractional Sobolev spaces $W^{s, p}\left({\mathbb{R}}^n\right)$ and $W_0^{s, p}(\Omega)$ as follows:
$$\begin{aligned}
W^{s, p}\left({\mathbb{R}}^n\right) & =\left\{u \in L^p\left({\mathbb{R}}^n\right):(-\Delta)^{\frac{s}{2}} u \in L^p\left({\mathbb{R}}^n\right)\right\}, \\
W_0^{s, p}(\Omega) & =\left\{u \in W^{s, p}\left({\mathbb{R}}^n\right): u=0 \text { on } {\mathbb{R}}^n \backslash \Omega\right\}.
\end{aligned}$$

Now, we state the following fractional Trudinger-Moser inequality on intervals of the real line and on the whole
line, which was established by Iula et al. ~\cite{Iula2016}.

\noindent\hypertarget{thm:C}{\textbf{Theorem C.}}(\cite{Iula2016}) For any interval $I\Subset\mathbb{R}$, when $\alpha\leq\pi$, it holds that
\begin{equation}\label{iula1}
\sup _{u \in W_0^{\frac{1}{2}, 2}(I),\left\|(-\Delta)^{\frac{1}{4}}u\right\|_{L^2(I)}\le 1}
\int_I\left(e^{\alpha u^2}-1\right) \mathrm{d} x<+\infty.
\end{equation}
On the whole line, for every $\alpha\leq\pi$, it holds that
\begin{equation}\label{iula2}
\sup_{\substack{u\in W^{\frac{1}{2},2}(\mathbb{R}),
\|(-\Delta)^{\frac{1}{4}}u\|_2^2+\|u\|_2^2\leq 1}}
\int_{\mathbb{R}} \bigl(e^{\alpha u^2}-1\bigr)\,dx <+\infty.
\end{equation}

More generally, Martinazzi~\cite{M-2015} established \eqref{iula1} for every open set of finite measure, including disconnected sets.
In 2020, Mancini and Martinazzi~\cite{MM2019} proved that if the constraint in \eqref{iula1} is replaced by the condition
$\|(-\Delta)^{\frac{1}{4}}u\|_{L^2(\mathbb{R})}\leq 1$, then the corresponding supremum is attained for every $\alpha\in(0,\pi]$.
On the whole line, they showed that there exists $\alpha^*\in(0,\pi)$ such that the supremum in \eqref{iula2} is attained for every
$\alpha\in[\alpha^*,\pi]$.
By contrast, Takahashi~\cite{Takahashi2019} proved that the supremum in \eqref{iula2}
is not attained for sufficiently small $\alpha>0$.

In 2021, Zhu and Liu~\cite{Zhu-Liu} established a singular fractional Trudinger-Moser inequality on bounded intervals.
Recently, Chen et al.\cite{C-W-Z-ANS} strengthened the fractional Trudinger-Moser inequality by subtracting the $L^2$ norm from the fractional energy. Let $I$ be a bounded interval of \(\mathbb R\) and \(\lambda_1(I)\) denote the first eigenvalue of the nonlocal operator \((-\Delta)^{\frac12}\) with the Dirichlet boundary:
$$\lambda_1(I):=\inf_{u\in W_0^{\frac{1}{2},2}(I)\setminus\{0\}}
\frac{\|(-\Delta)^{\frac{1}{4}}u\|_{L^2(\mathbb{R})}^2}{\|u\|_{L^2(I)}^2}.$$

\noindent\textbf{Theorem D.}(\cite{C-W-Z-ANS})
Let $I\subset\mathbb{R}$ be a bounded interval. For every $0\leq\alpha<\lambda_1(I)$, there holds
\begin{equation}\label{eqchen}
\sup _{u \in W_0^{\frac{1}{2}, 2}(I),\|(-\Delta)^{\frac{1}{4}} u\|_2^2-\alpha\|u\|_2^2 \leq 1} \int_I {e^{\pi u^2}}d x<+\infty.
\end{equation}
Moreover, they established the existence result for the inequality \eqref{eqchen}.

Motivated by the above results, this article is devoted to establishing the singular fractional Trudinger-Moser inequality and the existence of extremals, which extends the results of \cite{C-W-Z-ANS} to the weighted case.
We state the main results as the following two theorems.
\begin{theorem}\label{thm1}
Let $I$ be a bounded interval of $\mathbb{R}$ and $\lambda_1(I)$ be the first eigenvalue of $(-\Delta)^{\frac{1}{2}}$ with Dirichlet boundary. For any $0<\beta<1$ and $0 \leq \alpha<\lambda_1(I)$, there holds
\begin{equation}\label{eq-1}
\sup _{u \in W_0^{\frac{1}{2}, 2}(I),\|u\|_{\frac{1}{2}, \alpha}^2 \leqslant 1} \int_I \frac{e^{\pi(1-\beta) u^2 }}{|x|^\beta}dx<+\infty,
\end{equation}
where $\|u\|_{\frac{1}{2}, \alpha}^2=\|(-\Delta)^{\frac{1}{4}} u\|_2^2-\alpha\|u\|_2^2$.
\end{theorem}

\begin{theorem}\label{thm2}
Under the assumptions of Theorem~\ref{thm1}, there exists a nonnegative function $u_0\in W_0^{\frac12,2}(I)$ with
$\|u_0\|_{\frac12,\alpha}^2=1$ such that
\begin{equation}\label{eq-u*}
\int_I \frac{e^{\pi(1-\beta)u_0^2}}{|x|^\beta}\,dx=
\sup _{u \in W_0^{\frac{1}{2}, 2}(I),\|u\|_{\frac{1}{2}, \alpha}^2 \leqslant 1} \int_I \frac{e^{\pi(1-\beta)u^2}}{|x|^\beta}dx.
\end{equation}
\end{theorem}

\begin{remark}
In this paper, we directly prove Theorem \ref{thm2}, from which Theorem \ref{thm1} follows immediately.
\end{remark}
Denote $v=\left(1+\alpha\|u\|_{L^2}^2\right)^{\frac{1}{2}} u$, direct computation gives
$$\|(-\Delta)^{\frac{1}{4}} v\|_{L^2}^2-\alpha\|v\|_{L^2}^2 \leq(1+\alpha\|u\|_{L^2}^2)(1-\alpha\|u\|_{L^2}^2) \leq 1.$$
Then, by applying Theorem \ref{thm1} and \ref{thm2}, we derive the singular fractional Trudinger-Moser inequality involving the $L^2$ norm and the existence of extremals. We write this result as the following corollary.
\begin{corollary} For any $0<\beta<1$ and $0 \leq \alpha<\lambda_1(I)$, there holds
\begin{equation}\label{eqsl2}
\sup _{u \in W_0^{\frac{1}{2}, 2}(I),\|(-\Delta)^{\frac{1}{4}} u\|_2^2 \leq 1} \int_I \frac{e^{\pi(1-\beta) u^2(1+\alpha\|u\|_2^2)}}{|x|^\beta} {d} x<+\infty.
\end{equation}
Furthermore, the inequality \eqref{eqsl2} can be attained by some function $u_0 \in W_0^{\frac{1}{2}, 2}(I)$ satisfying
$\|(-\Delta)^{\frac{1}{4}} u\|_2^2 =1$.
\end{corollary}

In the unweighted case of the fractional Trudinger-Moser inequality, Chen et al.~\cite{C-W-Z-ANS} exploit translation invariance and symmetric decreasing rearrangement to reduce the problem to the radial case. In our setting, however, the weight $|x|^{-\beta}$ fixes the singularity at the origin and breaks translation invariance. Moreover, symmetric decreasing rearrangement cannot be applied directly. A crucial step in our analysis is to rule out the possibility that $|x_\varepsilon|^{1-\beta}/r_\varepsilon\to+\infty$ by invoking the classification result of Da Lio et al.~\cite{Da-Lio}. It follows that $|x_\varepsilon|^{1-\beta}/r_\varepsilon\leq C$.
Applying the classification theorem in~Delatorre et al. \cite{Dela-Man}  to the resulting singular limiting equation, we obtain the explicit blow-up profile (see Lemma~\ref{lem3.2}).
The precise characterization of this profile also enables us to derive the sharp upper bound for the functional under the blow-up assumption. Finally, by constructing suitable test functions, we rule out blow-up and thereby complete the proof of our main theorem.

The organization of this paper is as follows. In Section~\ref{2}, we establish the Lions' type concentration-compactness principle and prove subcritical singular fractional Trudinger-Moser inequality and the existence of extremals. Section~\ref{3} is devoted to the asymptotic behavior of the maximizing sequence $u_\varepsilon$ near and away from the blow-up point. Near the blow-up point,  a crucial step is to classify the solutions to the limit equation by the classification result established  by Delatorre  et al. in \cite{Dela-Man}. Away from the blow-up point, we show that $c_\varepsilon u_\varepsilon$ converges to the associated Green function with pole at the origin. In Section~\ref{4}, we  carry out the capacity estimates to derive an upper bound for the singular fractional Trudinger-Moser inequality. In Section~\ref{5}, we construct a test function whose energy can exceed the upper bound, which yields a contradiction.

\section{Subcritical singular fractional Trudinger-Moser inequality and the maximizing sequences}\label{2}
Throughout this paper, let $I=(-a,b)$, where $a,b>0$, be a bounded open interval containing the origin.

In this section, we show the existence of extremals for the subcritical singular fractional Trudinger-Moser inequality. Then, we construct a maximizing sequence for the critical singular fractional Trudinger-Moser inequality \eqref{eq-1}.
To achieve this goal, we first prove the Lions' type concentration-compactness principle.
\begin{lemma}\label{lem2.1}
Let $u_{\varepsilon} \in W_0^{\frac{1}{2}, 2}(I)$ satisfying  $\left\|u_{\varepsilon}\right\|_{\frac{1}{2}, \alpha}^2=1$ and $u_{\varepsilon} \rightharpoonup u_0 \not \equiv 0$ in $W_0^{\frac{1}{2}, 2}(I)$. Then, for any $0<\beta<1$ and  $0<p<\frac{1}{1-\| u_0\|^2_{ \frac{1}{2}, \alpha}}$, there holds
$$\limsup _{\varepsilon \rightarrow 0} \int_I \frac{e^{\pi(1-\beta) p u_{\varepsilon}^2}}{|x|^\beta} dx<+\infty.$$
\end{lemma}

\begin{proof}
Applying the compactness of the Sobolev embedding theorem, we have $\left\|u_{\varepsilon}\right\|_2^2 \rightarrow\left\|u_0\right\|_2^2$ when $\varepsilon \rightarrow 0$. Since $u_0\not\equiv 0$ and $\left\|u_{\varepsilon}\right\|_{\frac{1}{2}, \alpha}^2=1$, it is easy to obtain that
$$\lim _{\varepsilon \rightarrow 0}\|(-\Delta)^{\frac{1}{4}}\left(u_{\varepsilon}-u_0\right)\|_2^2=1-\|u_0\|_{\frac{1}{2}, \alpha}^2<1 .$$
For any $0<p<\frac{1}{1-\left\|u_0\right\|_{\frac{1}{2}, \alpha}^2}$ and $\delta>0$, using the H\"{o}lder inequality, we obtain that there exist $r>1, s>1$ with $\frac{1}{r}+\frac{1}{s}=1$ such that the following inequality holds
\begin{equation*}\begin{split}
&\int_I \frac{e^{\pi (1-\beta)p u_{\varepsilon}^2}}{|x|^\beta} d x \leq \int_I \frac{e^{\pi(1-\beta) p(1+\delta)\left(u_{\varepsilon}-u_0\right)^2+\pi (1-\beta) p\left(1+\frac{1}{\delta}\right) u_0^2}}{|x|^\beta} d x \\
&\leq\left(\int_I \frac{e^{\pi(1-\beta) p(1+\delta)\left(u_{\varepsilon}-u_0\right)^2 \cdot r}}{|x|^\beta} d x\right)^{1 / r} \cdot\left(\int_I \frac{e^{\pi(1-\beta ) p\left(1+\frac{1}{\delta}\right) u_0^2 \cdot s}}{|x|^\beta} d x\right)^{1 / s}.
\end{split}\end{equation*}
Taking $\delta$ sufficiently close to 0 and $r$ sufficiently close to 1 and applying the singular fractional Trudinger-Moser inequality established by Zhu and Liu \cite{Zhu-Liu}, we obtain that the last term in the above inequality can be controlled by
$$\left(\int_I \frac{\exp \Big(\pi (1-\beta) \frac{\left(u_{\varepsilon}-u_0\right)^2}{\left\|(-\Delta)^{\frac{1}{4}}\left(u_{\varepsilon}-u_0\right)\right\|_2^2}\Big) }{|x|^\beta}dx\right)^{1/r} \cdot\left(\int_I \frac{e^{\pi(1-\beta) p\left(1+\frac{1}{\delta}\right) u_0^2 \cdot s} }{|x|^\beta}d x\right)^{1 / s}<\infty.$$
Hence, we complete the proof.
\end{proof}

For the sake of simplicity, for any $0<\varepsilon<\pi(1-\beta)$, denote
\begin{equation*}
S_{\varepsilon}=\sup _{u \in W_0^{\frac{1}{2}, 2}(I),\|u\|_{\frac{1}{2}, \alpha}^2 \leq 1} \int_I \frac{e^{(\pi(1-\beta)-\varepsilon) u^2}}{|x|^\beta}dx.
\end{equation*}
Next, we show that there exists $u_{\varepsilon} \in W_0^{\frac{1}{2}, 2}(I)$ with $\left\|u_{\varepsilon}\right\|_{\frac{1}{2}, \alpha}^2=1$ such that $$S_{\varepsilon}=\int_I \frac{e^{(\pi(1-\beta)-\varepsilon) u_\varepsilon^2}}{|x|^\beta} dx.$$

\begin{lemma}\label{lem2.2}
$S_\varepsilon$ can be attained by a nonnegative function $u_\varepsilon\in W_0^{\frac{1}{2},2}(I)$ with
$\|u_\varepsilon\|_{\frac{1}{2},\alpha}^2=1$.
\end{lemma}

\begin{proof}
Set $u_j \in W_0^{\frac{1}{2}, 2}(I)$ be a maximizing sequence for $S_{\varepsilon}$, which means $\left\|u_j\right\|_{\frac{1}{2}, \alpha}^2=1$ and $$\lim _{j \rightarrow \infty} \int_I \frac{e^{(\pi(1-\beta)-\varepsilon) u_j^2}}{|x|^\beta} dx=S_{\varepsilon}.$$
Since $0 \leq \alpha<\lambda_1(I)$ and $\left\|u_j\right\|_{\frac{1}{2}, \alpha}^2=1$, we know that $\left\{u_j\right\}$ is bounded in $W_0^{\frac{1}{2}, 2}(I)$. Applying the Sobolev compact imbedding theorem, one can find a subsequence which we still denote by $u_j$ satisfying
$$\left\{\begin{array}{l}
u_j \rightharpoonup u_{\varepsilon} \quad \text { in } W_0^{\frac{1}{2}, 2}(I), \\
u_j \rightarrow u_{\varepsilon} \quad \text { in } L^2(I), \\
u_j \rightarrow u_{\varepsilon} \quad \text { a.e. in } I .
\end{array}\right.	$$

We first claim that $u_{\varepsilon} \not\equiv0$  by contradiction. If $u_{\varepsilon} \equiv 0$, then $\lim\limits_{j \rightarrow \infty}\|(-\Delta)^{\frac{1}{4}} u_j\|_2^2=1$. By the singular fractional Trudinger-Moser inequality, for some $p>1$, $\frac{ e^{(\pi(1-\beta)-\varepsilon) u_j^2}}{|x|^\beta}$ is bounded in $L^p(I)$. By the Vitali convergent theorem, one can derive that $S_\varepsilon=\int_I\frac{1}{|x|^\beta}\,dx$, which contradicts the definition of $S_\varepsilon>\int_I\frac{1}{|x|^\beta}\,dx$. Hence $u_{\varepsilon} \not\equiv 0$.

By the Lions' type concentration-compactness (Lemma \ref{lem2.1}) and the H\"{o}lder inequality, we can obtain that $\frac{ e^{(\pi(1-\beta)-\varepsilon) u_j^2}}{|x|^\beta}$ is bounded in $L^p(I)$ for some $p>1$. It follows from the Vitali convergence theorem that
$$S_\varepsilon=\lim_{j\rightarrow\infty}\int_I \frac{e^{(\pi(1-\beta)-\varepsilon) {u}_{j}^2} }{|x|^\beta} dx = \int_I \frac{e^{(\pi(1-\beta)-\varepsilon) u_{\varepsilon}^2} }{|x|^\beta}dx.$$
This implies that $u_\varepsilon$ is actually an extremal function for $S_\varepsilon$. Also one can see that $|u_\varepsilon|$ attains the supremum $S_\varepsilon$. Hence $u_\varepsilon$ can be chosen such that $u_\varepsilon\geq0$.

Finally, we claim that $\|u_\varepsilon\|_{\frac{1}{2},\alpha}^2=1$.
Otherwise, since $u_\varepsilon\not\equiv0$, we have
$0<\|u_\varepsilon\|_{\frac{1}{2},\alpha}^2<1$.
By the definition of $S_\varepsilon$ we obtain
$$\begin{aligned}
S_\varepsilon
\geq\int_I\frac{\exp\left((\pi(1-\beta)-\varepsilon)\frac{u_\varepsilon^2}{\|u_\varepsilon\|_{\frac{1}{2},\alpha}^2}\right)}{|x|^\beta}\,dx
>\int_I\frac{e^{(\pi(1-\beta)-\varepsilon)u_\varepsilon^2}}{|x|^\beta}\,dx =S_\varepsilon,
\end{aligned}$$
which is a contradiction. Therefore, $\|u_\varepsilon\|_{\frac{1}{2},\alpha}^2=1$.
\end{proof}

Next, we show that $\{u_\varepsilon\}$ is a maximizing sequence for the critical singular fractional Trudinger-Moser inequality \eqref{eq-1}.

\begin{lemma}\label{lem2.3}  For any $0<\beta<1$ and $0 \leq \alpha<\lambda_1(I)$, there holds
\begin{equation*}
\lim _{\varepsilon \rightarrow 0} S_{\varepsilon}=\sup _{u \in W_0^{\frac{1}{2}, 2}(I),\|u\|_{\frac{1}{2}, \alpha}^2=1} \int_I \frac{e^{\pi(1-\beta) u^2}}{|x|^\beta} dx.
\end{equation*}
\end{lemma}
\begin{proof}
For any $u \in W_0^{\frac{1}{2}, 2}(I)$ and $\|u\|_{\frac{1}{2}, \alpha}^2=1$, according to Fatou's lemma, we have
$$\int_I \frac{e^{\pi(1-\beta) u^2}}{|x|^\beta} dx \leq \liminf _{\varepsilon \rightarrow 0} \int_I \frac{e^{(\pi(1-\beta)-\varepsilon) u^2} }{|x|^\beta}dx \leq \liminf _{\varepsilon \rightarrow 0} S_{\varepsilon}.$$
Therefore
$$\sup _{u \in W_{0}^{\frac{1}{2}, 2}(I),\|u\|_{\frac{1}{2}, \alpha}^2=1} \int_I \frac{e^{\pi(1-\beta) u^2} }{|x|^\beta}dx \leq \liminf _{\varepsilon \rightarrow 0} S_{\varepsilon}.$$	
On the other hand, it is obvious that
$$\sup _{u \in W_0^{\frac{1}{2}, 2}(I),\|u\|_{\frac{1}{2}, \alpha}^2=1} \int_I \frac{e^{\pi(1-\beta) u^2}}{|x|^\beta} dx \geq \lim _{\varepsilon \rightarrow 0} S_{\varepsilon}.$$
Hence, we accomplish this proof.
\end{proof}

Now, we are ready to pick up $u_{\varepsilon}$ as the maximizing sequences for the singular Trudinger-Moser inequality \eqref{eq-1}. By Euler-Lagrange multiplier theorem, we get that $u_{\varepsilon}$ satisfies the Euler-Lagrange equation
\begin{equation}\begin{split}\label{eq-EL}
\left\{\begin{array}{l}
(-\Delta)^{\frac{1}{2}} u_{\varepsilon}-\alpha u_{\varepsilon}=\frac{1}{\lambda_{\varepsilon}|x|^\beta} u_{\varepsilon} e^{(\pi(1-\beta)-\varepsilon) u_{\varepsilon}^2} \  \ \text { in } I,\\
\|(-\Delta)^{\frac{1}{4}} u_{\varepsilon}\|_2^2-\alpha\|u_{\varepsilon}\|_2^2=1, \\
\lambda_{\varepsilon}=\int_I \frac{u_{\varepsilon}^2 e^{(\pi(1-\beta)-\varepsilon) u_{\varepsilon}^2}}{|x|^\beta} d x. \\
\end{array}\right.
\end{split}\end{equation}
By an inequality $e^{t^2}\le 1+t^2e^{t^2}$, we have
$$\int_\I |x|^{-\beta}e^{(\pi(1-\beta)-\varepsilon)u_\varepsilon^2}\,dx
\le \int_\I |x|^{-\beta}\,dx+\pi\lambda_{\varepsilon}.$$
On the other hand, since $u_\varepsilon$ is a maximizer, for every admissible
$v\not\equiv 0$,
$$\int_I \frac{e^{(\pi(1-\beta)-\varepsilon)u_\varepsilon^{2}}}{|x|^{\beta}}\,dx
\;\ge\; \int_I \frac{e^{(\pi(1-\beta)-\varepsilon)v^{2}}}{|x|^{\beta}}\,dx
\;>\; \int_I |x|^{-\beta}\,dx.$$
Combining the two displays yields
\begin{equation}\label{lambda}
\liminf_{\epsilon\to0}\lambda_\varepsilon>0 .
\end{equation}
By Lemma~2.3 in \cite{Iula2016}, both $u_\varepsilon$ and $u_\varepsilon e^{(\pi(1-\beta)-\varepsilon)u_\varepsilon^2}$
belong to $L^p(I)$ for every $1\leq p<\infty$. For any $1<q<1/\beta$, we choose $q<t<1/\beta$, so that $|x|^{-\beta}\in L^t(I)$.
Applying H\"older's inequality with conjugate exponents $t/q$ and $t/(t-q)$, we obtain that
\begin{equation*}\begin{aligned}
&\int_I |x|^{-\beta q}
\left|u_\varepsilon e^{(\pi(1-\beta)-\varepsilon)u_\varepsilon^2}\right|^q\,dx\\
&\leq\left(\int_I |x|^{-\beta t}\,dx\right)^{q/t}
\left(\int_I\left|u_\varepsilon e^{(\pi(1-\beta)-\varepsilon)u_\varepsilon^2}\right|^{qt/(t-q)}\,dx\right)^{(t-q)/t}<\infty.
\end{aligned}\end{equation*}
Hence $|x|^{-\beta}u_\varepsilon e^{(\pi(1-\beta)-\varepsilon)u_\varepsilon^2}\in L^q(I)$.
Since $\alpha u_\varepsilon\in L^q(I)$ as well, it follows from \eqref{eq-EL} that $(-\Delta)^{1/2}u_\varepsilon\in L^q(I)$.
By elliptic regularity, we have
$$u_\varepsilon\in C^{0,\gamma}(\overline I)\cap C^\infty(I\setminus\{0\})\text{ for some }0<\gamma<\min\{\tfrac12,1-\beta\}.$$

Since $u_{\varepsilon}$ is bounded in $W_0^{\frac{1}{2}, 2}(I)$, combining the Banach-Alaoglu theorem and the fractional compact Sobolev embedding theorem, we can assume that
\begin{equation}\label{eq-U0}\left\{\begin{aligned}
u_{\varepsilon} &\rightharpoonup u_0 &&\text{in } W_0^{\frac{1}{2}, 2}(I),\\
u_{\varepsilon} &\to u_0 &&\text{in } L^q(I),\quad \forall q\in[1,+\infty),\\
u_{\varepsilon} &\to u_0 &&\text{a.e. in } I.
\end{aligned}\right.\end{equation}
Denote $c_{\varepsilon}=\max _I u_{\varepsilon}.$
If $c_\varepsilon$ is bounded, then for any $u\in W^{\frac12,2}_0(I)$ with
$\|u\|_{\frac12,\alpha}^2\le1$, we have by the Lebesgue dominated convergence
theorem
\begin{equation*}\begin{aligned}
\int_I|x|^{-\beta}e^{\pi(1-\beta)u^2}\,dx
&=\lim_{\varepsilon\to0}\int_I|x|^{-\beta}e^{(\pi(1-\beta)-\varepsilon)u^2}\,dx\\
&\le\lim_{\varepsilon\to0}\int_I|x|^{-\beta}e^{(\pi(1-\beta)-\varepsilon)u_\varepsilon^2}\,dx\\
&=\int_I|x|^{-\beta}e^{\pi(1-\beta)u_0^2}\,dx .
\end{aligned}\end{equation*}
Hence $u_0$ is the desired extremal function, or equivalently \eqref{eq-u*} holds. Henceforth, we can assume that $c_{\varepsilon}=u_{\varepsilon}(x_\varepsilon)\rightarrow +\infty$ and $ x_{\varepsilon}\to x_0\in\overline{I}$ as $\varepsilon\to 0$.

\begin{lemma}\label{lem2.4} We have $u_0\equiv 0$, $x_0=0$ and $|(-\Delta)^{\frac{1}{4}} u_{\varepsilon}|^2 dx \rightharpoonup\delta_0$,
where $\delta_0$ denotes the Dirac measure centered at $0$.
\end{lemma}
\begin{proof}
Suppose that $u_0 \not\equiv 0$. By Lemma~\ref{lem2.1} and H\"older's inequality, there exists $p > 1$ such that
$$\limsup_{\varepsilon \to 0} \left\| \frac{e^{(\pi(1-\beta)-\varepsilon)u_\varepsilon^2}}{|x|^\beta} \right\|_{L^p(I)} < \infty.$$ Fix $1<q<p$.
Since $\{u_\varepsilon\}$ is uniformly bounded in $L^r(I)$ for every $1\leq r<\infty$, the above $L^p$ bound and H\"older's inequality give
$$\left\| \frac{u_\varepsilon e^{(\pi(1-\beta)-\varepsilon)u_\varepsilon^2}} {|x|^\beta} \right\|_{L^q(I)}\leq C$$
for all sufficiently small $\varepsilon>0$. It then follows from \eqref{eq-EL} and \eqref{lambda} that
$\|(-\Delta)^{1/2} u_\varepsilon\|_{L^q(I)}\leq C$.
By elliptic estimates, $u_\varepsilon$ is uniformly bounded on $\overline I$, contradicting $c_\varepsilon\to+\infty$.
Hence $u_0\equiv0$.

Since $u_\varepsilon\to0$ in $L^2(I)$, the normalization gives $\|(-\Delta)^{1/4}u_\varepsilon\|_{L^2(\mathbb R)}^2=1+o(1)$.
Passing to a subsequence, we may assume that $|(-\Delta)^{1/4}u_\varepsilon|^2\,dx\rightharpoonup\mu$ in the sense of measures on $\mathbb R$.
If $\mu\ne\delta_{x_0}$, we may choose a cutoff $\eta$ equal to one on some $B_r(x_0)$ such that
$\limsup_{\varepsilon\to0}\|(-\Delta)^{1/4}(\eta u_\varepsilon)\|_2^2<1$.
The subcritical singular Trudinger-Moser inequality gives
$$\left\||x|^{-\beta}e^{(\pi(1-\beta)-\varepsilon)u_\varepsilon^2}
\right\|_{L^p(I\cap B_r(x_0))}\le C\quad\text{for some }p>1.$$
By H\"older's inequality and elliptic estimates, $u_\varepsilon$ is uniformly bounded in $I\cap B_{r/2}(x_0)$.
Since $x_\varepsilon\to x_0$, this contradicts $u_\varepsilon(x_\varepsilon)\to+\infty$. Hence $\mu=\delta_{x_0}$.

Suppose that $x_0\ne0$. Denote
$$g_\varepsilon:=\lambda_\varepsilon^{-1}|x|^{-\beta}u_\varepsilon e^{(\pi(1-\beta)-\varepsilon)u_\varepsilon^2}.$$
Choose $\eta\in C_c^\infty(\mathbb R\setminus\{x_0\})$ such that $\eta\equiv1$ on $B_{|x_0|/2}(0)$. By the commutator estimate,
we have $\|(-\Delta)^{1/4}(\eta u_\varepsilon)\|^2_2\to0$.
The fractional Trudinger-Moser inequality and H\"older's inequality yield a uniform $L^{q_1}(I\cap B_{|x_0|/2}(0))$
bound on $g_\varepsilon$ for some $1<q_1<1/\beta$.
On $I\setminus B_{|x_0|/2}(0)$, the weight is bounded by $(|x_0|/2)^{-\beta}$. The same inequalities give a uniform
bound on $g_\varepsilon$ in $L^{q_2}(I\setminus B_{|x_0|/2}(0))$ for some $q_2>1$. Consequently, $g_\varepsilon$ is uniformly bounded
in $L^q(I)$ for $q=\min\{q_1,q_2\}>1$.
Applying elliptic estimates to \eqref{eq-EL}, we have $c_\varepsilon\le C$, contradicting $c_\varepsilon\to+\infty$.
Hence $x_0=0$.
\end{proof}	

\section{Blow-up analysis}\label{3}
In this section, we use blow-up analysis to study the asymptotic behavior of the maximizing sequence $u_{\varepsilon}$ near and far from the blow-up point.

Set
$$r_{\varepsilon}:=\frac{\lambda_{\varepsilon}}{c_{\varepsilon}^2 e^{(\pi(1-\beta)-\varepsilon) c_{\varepsilon}^2}}.$$
Fix $0<\tau<1-\beta$.
Using $\frac{\pi(1-\beta-\tau)}{2}u_\varepsilon^2 \le e^{\frac{\pi(1-\beta-\tau)}{2}u_\varepsilon^2}$ and Lemma~\ref{lem2.2}, we obtain that
\begin{equation}\label{eq-reps}\begin{aligned}
0\le r_\varepsilon e^{\pi\tau c_\varepsilon^2}
&=\frac{1}{c_\varepsilon^2}\int_I \frac{u_\varepsilon^2 e^{\pi\tau u_\varepsilon^2}}{|x|^\beta}\exp\!\Big(\bigl(\pi(1-\beta-\tau)-\varepsilon\bigr)
\bigl(u_\varepsilon^2-c_\varepsilon^2\bigr)\Big)\,dx \\
&\le\frac{1}{c_\varepsilon^2}\int_I \frac{u_\varepsilon^2 e^{\pi\tau u_\varepsilon^2}}{|x|^\beta}\,dx \\
&\le\frac{2}{\pi(1-\beta-\tau)c_\varepsilon^2}\int_I \frac{e^{\frac{\pi(1-\beta+\tau)}{2}u_\varepsilon^2}}{|x|^\beta}\,dx
\longrightarrow 0\quad\text{as}\quad\varepsilon\to0.
\end{aligned}\end{equation}

Denote
$I_\varepsilon:=\{x\in\mathbb{R}:x_\varepsilon+r_\varepsilon^{1/(1-\beta)}x\in I\}.$
For \(x\in\mathbb{R}\), define
$$\psi_\varepsilon(x):=c_\varepsilon^{-1}u_\varepsilon\!\left(x_\varepsilon+r_\varepsilon^{1/(1-\beta)}x\right),
\qquad
\varphi_\varepsilon(x):=c_\varepsilon(u_\varepsilon\!\left(x_\varepsilon+r_\varepsilon^{1/(1-\beta)}x\right)-c_\varepsilon).$$

\begin{lemma}\label{lem3.1}	We have
\begin{equation}\label{eq-psi_0}
\psi_\varepsilon\to1\text{ in }C^0_{\mathrm{loc}}(\mathbb R)\text{ as }\varepsilon\to0.
\end{equation}
\end{lemma}

\begin{proof}
For $x\in I_\varepsilon$, a direct calculation gives
\begin{equation}\label{eq-psi}\begin{aligned}
(-\Delta)^{\frac12}\psi_\varepsilon(x)
&=\frac{r_\varepsilon^{1/(1-\beta)}}{c_\varepsilon}\, u_\varepsilon(x_\varepsilon+r_\varepsilon^{1/(1-\beta)}x)
\left(\alpha+\frac{e^{(\pi(1-\beta)-\varepsilon)u_\varepsilon^2(x_\varepsilon+r_\varepsilon^{1/(1-\beta)}x)}}
{\lambda_\varepsilon\left|x_\varepsilon+r_\varepsilon^{1/(1-\beta)}x\right|^\beta}\right)\\
&=\alpha r_\varepsilon^{1/(1-\beta)}\psi_\varepsilon(x)
+\frac{\psi_\varepsilon(x)e^{(\pi(1-\beta)-\varepsilon)c_\varepsilon^2(\psi_\varepsilon^2(x)-1)}}
{c_\varepsilon^2\left|x+r_\varepsilon^{-1/(1-\beta)}x_\varepsilon\right|^\beta}.
\end{aligned}\end{equation}
In view of \eqref{eq-reps} and $x_\varepsilon\to0$, we have $I_\varepsilon\to\mathbb R$.
Noting that $0\leq\psi_\varepsilon\leq1$ and the weights $\left|x+r_\varepsilon^{-1/(1-\beta)}x_\varepsilon\right|^{-\beta}$
are uniformly bounded in $L^p_{\mathrm{loc}}(\mathbb R)$ for every $1<p<1/\beta$, we deduce from \eqref{eq-psi} that
$$(-\Delta)^{\frac{1}{2}}\psi_\varepsilon\to0\quad\text{in }L^p_{\mathrm{loc}}(\mathbb R).$$
Applying elliptic estimates, we have that $\psi_\varepsilon\to\psi_0$ in $C^0_{\mathrm{loc}}(\mathbb R)$.
Passing to the limit in \eqref{eq-psi}, we obtain $(-\Delta)^{\frac{1}{2}}\psi_0=0$ in $\mathbb R$.
Since $0\leq\psi_0\leq1$ and $\psi_0(0)=1$, the Liouville theorem yields $\psi_0\equiv1$ in $\mathbb R$.
Hence, we conclude that $\psi_\varepsilon\to1$ in $C^0_{\mathrm{loc}}(\mathbb R).$
\end{proof}
\begin{lemma}\label{lem3.2}
We have
$\varphi_\varepsilon\to\varphi_0\text{ in }C^1_{\mathrm{loc}}(\mathbb R\setminus\{0\})
\cap C^0_{\mathrm{loc}}(\mathbb R)\text{ as }\varepsilon\to0,$ where
\begin{equation}\label{eq-phi_0}
\varphi_0(x)=-\frac{1}{2\pi(1-\beta)}\ln\left(1+2\pi\tan\frac{\pi\beta}{2}\,|x|^{1-\beta}
+\frac{\pi^2}{\cos^2(\pi\beta/2)}|x|^{2(1-\beta)}\right).
\end{equation}
\end{lemma}

\begin{proof}
Now, we distinguish two cases to proceed.

\emph{Case 1: $|x_\varepsilon|^{1-\beta}/r_\varepsilon\to+\infty$.}

Denote
$ I_{1,\varepsilon}:=\{x\in\mathbb R:\ x_\varepsilon +|x_\varepsilon|^{\beta}r_\varepsilon x\in I\}.$ For $x\in I_{1,\varepsilon}$, define
$$w_\varepsilon(x):=c_\varepsilon^{-1}u_\varepsilon(x_\varepsilon+|x_\varepsilon|^{\beta}r_\varepsilon x),
\qquad
v_\varepsilon(x):=c_\varepsilon\big(u_\varepsilon(x_\varepsilon+|x_\varepsilon|^{\beta}r_\varepsilon x)-c_\varepsilon\big).$$
A direct computation from \eqref{eq-EL} gives, for $x\in I_{1,\varepsilon}$,
\begin{equation}\label{eq-w}\begin{aligned}
(-\Delta)^{\frac12}w_\varepsilon(x)
&=\frac{|x_\varepsilon|^\beta r_\varepsilon}{c_\varepsilon}\,u_\varepsilon(x_\varepsilon+|x_\varepsilon|^\beta r_\varepsilon x)
\left(\alpha+\frac{e^{(\pi(1-\beta)-\varepsilon)u_\varepsilon^2(x_\varepsilon+|x_\varepsilon|^\beta r_\varepsilon x)}}
{\lambda_\varepsilon\left|x_\varepsilon+|x_\varepsilon|^\beta r_\varepsilon x\right|^\beta}\right)\\
&=\alpha|x_\varepsilon|^\beta r_\varepsilon w_\varepsilon(x)
+\frac{|x_\varepsilon|^\beta w_\varepsilon(x)e^{(\pi(1-\beta)-\varepsilon)c_\varepsilon^2(w_\varepsilon^2(x)-1)}}
{c_\varepsilon^2\big|x_\varepsilon+|x_\varepsilon|^\beta r_\varepsilon x\big|^\beta}
\end{aligned}\end{equation}
and
\begin{equation}\label{eq-v}\begin{aligned}
(-\Delta)^{\frac12}v_\varepsilon(x)
&=c_\varepsilon |x_\varepsilon|^\beta r_\varepsilon\,u_\varepsilon(x_\varepsilon+|x_\varepsilon|^\beta r_\varepsilon x)
\left(\alpha+\frac{e^{(\pi(1-\beta)-\varepsilon)u_\varepsilon^2(x_\varepsilon+|x_\varepsilon|^\beta r_\varepsilon x)}}
{\lambda_\varepsilon\left|x_\varepsilon+|x_\varepsilon|^\beta r_\varepsilon x\right|^\beta}\right)\\
&=\alpha |x_\varepsilon|^\beta r_\varepsilon c_\varepsilon^2 w_\varepsilon(x)
+\frac{|x_\varepsilon|^\beta w_\varepsilon(x)\,e^{(\pi(1-\beta)-\varepsilon)(1+w_\varepsilon(x))v_\varepsilon(x)}}
{\left|x_\varepsilon+|x_\varepsilon|^\beta r_\varepsilon x\right|^\beta}\\
&=\alpha |x_\varepsilon|^\beta r_\varepsilon \left(c_\varepsilon^2+v_\varepsilon(x)\right)
+\frac{|x_\varepsilon|^\beta \left(1+\frac{v_\varepsilon(x)}{c_\varepsilon^2}\right)e^{(\pi(1-\beta)-\varepsilon)
\left(2v_\varepsilon(x)+\frac{v_\varepsilon^2(x)}{c_\varepsilon^2}\right)}}{\big|x_\varepsilon+|x_\varepsilon|^\beta r_\varepsilon x\big|^\beta}.
\end{aligned}\end{equation}
Since \(0\le w_\varepsilon\le1\) and$|x_\varepsilon|^\beta|x_\varepsilon+|x_\varepsilon|^\beta r_\varepsilon x|^{-\beta}=1+o_\varepsilon(1)$
locally uniformly in \(\mathbb R\). By elliptic estimates applied to \eqref{eq-w},
we have \(w_\varepsilon\to w\) in \(C^0_{\mathrm{loc}}(\mathbb R)\),
after passing to a subsequence, where \(w\) satisfies $$(-\Delta)^{\frac{1}{2}}w=0\quad\text{in }\mathbb R.$$
Since \(0\le w\le1\) and \(w(0)=1\), the Liouville theorem gives \(w\equiv1\).

By applying elliptic estimates to \eqref{eq-v}, we obtain that \(v_\varepsilon\to v\) in \(C^0_{\mathrm{loc}}(\mathbb R)\), where $v$ satisfies
$$\begin{cases}
(-\Delta)^{\frac{1}{2}}v=e^{2\pi(1-\beta)v}&\text{in }\mathbb R,\\v(0)=0=\displaystyle\sup_{\mathbb R}v.
\end{cases}$$
On one hand, for any \(R>0\),
$$\begin{aligned}
\int_{B_R(0)}e^{2\pi(1-\beta)v}\,dx
&=\lim_{\varepsilon\to0}\int_{B_R(0)}e^{(\pi(1-\beta)-\varepsilon)
\left(u_\varepsilon^2(x_\varepsilon+|x_\varepsilon|^\beta r_\varepsilon x)-c_\varepsilon^2\right)}\,dx\\
&=\lim_{\varepsilon\to0}\lambda_\varepsilon^{-1}\int_{B_{R|x_\varepsilon|^\beta r_\varepsilon}(x_\varepsilon)}
|x_\varepsilon|^{-\beta}c_\varepsilon^2 e^{(\pi(1-\beta)-\varepsilon)u_\varepsilon^2(y)}\,dy\\
&=\lim_{\varepsilon\to0}\lambda_\varepsilon^{-1}\int_{B_{R|x_\varepsilon|^\beta r_\varepsilon}(x_\varepsilon)}
|y|^{-\beta}u_\varepsilon^2(y)e^{(\pi(1-\beta)-\varepsilon)u_\varepsilon^2(y)}\,dy\\&\le1.
\end{aligned}$$
This leads to $$\int_{\mathbb R}e^{2\pi(1-\beta)v}\,dx\le1.$$
On the other hand, by Theorem~1.8 in \cite{Da-Lio}
and $v(0)=0=\displaystyle\sup_{\mathbb R}v$, we have
$$v(x)=-\frac{1}{2\pi(1-\beta)}\ln\left(1+\pi^2(1-\beta)^2x^2\right),\ \ x\in\mathbb R.$$
See also Chen et al.~\cite{C-W-Z-ANS} and Mancini-Martinazzi~\cite{MM2019} for a similar blow-up profile.
Consequently,
$$\int_{\mathbb R}e^{2\pi(1-\beta)v}\,dx=\frac{1}{1-\beta}>1.$$
This contradiction indicates that Case 1 cannot occur.

\emph{Case 2: $|x_\varepsilon|^{1-\beta}/r_\varepsilon\le C$ for some constant $C$.}

Passing to a subsequence, we may assume that $r_\varepsilon^{-1/(1-\beta)}x_\varepsilon\to x^*\text{ for some }x^*\in\mathbb R.$ Moreover, by elliptic estimates and \eqref{eq-psi_0}, we have
\begin{equation}\label{eq-Psi_0}
\psi_\varepsilon\to1\quad\text{in }C^1_{\mathrm{loc}}(\mathbb R\setminus\{-x^*\})\cap C^0_{\mathrm{loc}}(\mathbb R).
\end{equation}
Clearly, for $x\in I_\varepsilon$, $\varphi_\varepsilon$ satisfies
the following equation in the distributional sense:
\begin{equation}\label{eq-phi}\begin{aligned}
(-\Delta)^{\frac12}\varphi_\varepsilon&=c_\varepsilon r_\varepsilon^{1/(1-\beta)}\,u_\varepsilon(x_\varepsilon+r_\varepsilon^{1/(1-\beta)}x)
\left(\alpha+\frac{e^{(\pi(1-\beta)-\varepsilon)u_\varepsilon^2(x_\varepsilon+r_\varepsilon^{1/(1-\beta)}x)}}
{\lambda_\varepsilon\left|x_\varepsilon+r_\varepsilon^{1/(1-\beta)}x\right|^\beta}\right)\\
&=\alpha r_\varepsilon^{1/(1-\beta)}c_\varepsilon^2 \psi_\varepsilon(x)
+\frac{\psi_\varepsilon(x)\,e^{(\pi(1-\beta)-\varepsilon)(1+\psi_\varepsilon(x))\varphi_\varepsilon(x)}}
{\left|x+r_\varepsilon^{-1/(1-\beta)}x_\varepsilon\right|^\beta}\\
&=\alpha r_\varepsilon^{1/(1-\beta)}(c_\varepsilon^2+\varphi_\varepsilon)
+\frac{(1+\frac{\varphi_\varepsilon}{c_\varepsilon^2})e^{(\pi(1-\beta)-\varepsilon)
\left(2\varphi_\varepsilon+\frac{\varphi_\varepsilon^2}{c_\varepsilon^2}\right)}}
{\left|x+r_\varepsilon^{-1/(1-\beta)}x_\varepsilon\right|^\beta}.
\end{aligned}\end{equation}
Since $c_\varepsilon^2r_\varepsilon^{1/(1-\beta)}\to0$, $\psi_\varepsilon\to1$ and $\varphi_\varepsilon(0)=0=\sup_{\mathbb R}\varphi_\varepsilon$, the right-hand side of \eqref{eq-phi} is uniformly bounded in $L^p_{\mathrm{loc}}(\mathbb R)$ for every $1<p<1/\beta$.
Applying elliptic estimates, we obtain that
$\varphi_\varepsilon\to\varphi_0\text{ in }C^1_{\mathrm{loc}}(\mathbb R\setminus\{-x^*\})\cap C^0_{\mathrm{loc}}(\mathbb R),$
where $\varphi_0$ is a solution to
$$(-\Delta)^{\frac{1}{2}}\varphi_0=|x+x^*|^{-\beta}e^{2\pi(1-\beta)\varphi_0}\quad\text{in }\mathbb R\setminus\{-x^*\}.$$
Let $y=x_\varepsilon+r_\varepsilon^{1/(1-\beta)}x$ with $|x+x^*|\leq R$.
For any fixed $R>|x^*|+1$ and all sufficiently small $\varepsilon$, there holds
$$|y|=r_\varepsilon^{1/(1-\beta)}|x+r_\varepsilon^{-1/(1-\beta)}x_\varepsilon|\leq2Rr_\varepsilon^{1/(1-\beta)}.$$
Combining \eqref{eq-Psi_0} and Fatou's lemma, we obtain
$$\begin{aligned}
&\int_{B_R(-x^*)}|x+x^*|^{-\beta}e^{2\pi(1-\beta)\varphi_0(x)}\,dx\\
&\quad\leq\limsup_{\varepsilon\to0}\int_{B_R(-x^*)}\left|x+r_\varepsilon^{-1/(1-\beta)}x_\varepsilon\right|^{-\beta}
\psi_\varepsilon^2e^{(\pi(1-\beta)-\varepsilon)(1+\psi_\varepsilon)\varphi_\varepsilon}\,dx\\
&\quad\leq\limsup_{\varepsilon\to0}\frac{1}{\lambda_\varepsilon}\int_{B_{2Rr_\varepsilon^{1/(1-\beta)}}(0)}
\frac{u_\varepsilon^2(y)e^{(\pi(1-\beta)-\varepsilon)u_\varepsilon^2(y)}}{|y|^\beta}\,dy\\&\quad\leq1.
\end{aligned}$$
Hence, we conclude that
\begin{equation}\label{condition1}
\int_{\mathbb R}|x+x^*|^{-\beta}e^{2\pi(1-\beta)\varphi_0(x)}\,dx\leq1.
\end{equation}
Fix \(0<R<1\), \(1<p<1/\beta\) and let \(p'=p/(p-1)\). Denote by \(h_\varepsilon\) the right-hand side of \eqref{eq-phi}.
Since \(h_\varepsilon\) is uniformly bounded in \(L^p_{\mathrm{loc}}(\mathbb R)\), we have
\(\|h_\varepsilon\|_{L^p(-1,1)}\le C\) for all sufficiently small \(\varepsilon\).
Set \(k_\varepsilon=-\varphi_\varepsilon\). Then \(0\le k_\varepsilon\le c_\varepsilon^2\) and \(k_\varepsilon(0)=0\).
Let \(P_R\) and \(G_R\) denote the Poisson kernel and the Green function of the Dirichlet problem for \((-\Delta)^{\frac{1}{2}}\) in \((-R,R)\). Since
$$k_\varepsilon-c_\varepsilon^2=-c_\varepsilon u_\varepsilon(x_\varepsilon+r_\varepsilon^{1/(1-\beta)}\,\cdot)\in W^{\frac{1}{2},2}(\mathbb R),$$
the representation formulas of Bucur~\cite[Theorem 2.10 and Theorem 3.2]{Bucur2016} at the origin yield
\begin{equation}\label{eq-profile1}\begin{aligned}
\int_{|y|>R}P_R(0,y)k_\varepsilon(y)\,dy
&=k_\varepsilon(0)+\int_{-R}^{R}G_R(0,y)h_\varepsilon(y)\,dy\\
&=\int_{-R}^{R}G_R(0,y)h_\varepsilon(y)\,dy.
\end{aligned}\end{equation}
The explicit formulas for \(P_R\) and \(G_R\) imply that
$$\begin{aligned}
P_R(0,y) &\ge \frac{R}{\pi y^2},&& |y|>R,\\
0\le G_R(0,y) &\le \frac{1}{\pi}\log\frac{2R}{|y|},&& 0<|y|<R.
\end{aligned}$$
By the change of variables \(y=Rt\), we obtain that \(\|G_R(0,\cdot)\|_{L^{p'}(-R,R)}\le C_p R^{1/p'}\).
Hence \eqref{eq-profile1} and H\"older's inequality give
\begin{equation}\label{eq-profile2}
R\int_{|y|>R}\frac{k_\varepsilon(y)}{y^2}\,dy\le \pi\|G_R(0,\cdot)\|_{L^{p'}(-R,R)}\|h_\varepsilon\|_{L^p(-R,R)}\le C R^{1/p'} .
\end{equation}
Applying Tonelli's theorem and integrating \eqref{eq-profile2} over \(0<R<1\), we obtain
$$\begin{aligned}
\frac12\int_{\mathbb R}\frac{|\varphi_\varepsilon(y)|}{1+y^2}\,dy
&\le \frac12\int_{|y|<1}k_\varepsilon(y)\,dy+\frac12\int_{|y|\ge1}\frac{k_\varepsilon(y)}{y^2}\,dy\\
&=\int_{\mathbb R}\frac{k_\varepsilon(y)}{y^2}\left(\int_0^{\min\{1,|y|\}}R\,dR\right)dy\\
&=\int_0^1 R\int_{|y|>R}\frac{k_\varepsilon(y)}{y^2}\,dy\,dR\le C.
\end{aligned}$$
Using Fatou's lemma, we conclude that
\begin{equation}\label{condition2}
\int_{\mathbb R}\frac{|\varphi_0(y)|}{1+y^2}\,dy<\infty .
\end{equation}
Since the required conditions follow from \eqref{condition1} and \eqref{condition2},  by Proposition~2.6 in \cite{Dela-Man} and \(\sup_{\mathbb R}\varphi_0=0\), we have
$$\varphi_0(x)=-\frac{1}{2\pi(1-\beta)}\ln\left(1+2\pi\tan\frac{\pi\beta}{2}\,|x+x^*|^{1-\beta}
+\frac{\pi^2}{\cos^2(\pi\beta/2)}|x+x^*|^{2(1-\beta)}\right).$$
Note that $$\varphi_0(0)=\lim_{\varepsilon\to0}\varphi_\varepsilon(0)=0.$$
Combining these two identities, we obtain $x^*=0$ and thus
\begin{equation*}
\varphi_0(x)=-\frac{1}{2\pi(1-\beta)}\ln\left(1+2\pi\tan\frac{\pi\beta}{2}\,|x|^{1-\beta}
+\frac{\pi^2}{\cos^2(\pi\beta/2)}|x|^{2(1-\beta)}\right).
\end{equation*}
It follows that
\begin{equation}\label{eq-phi_0=1}
\int_{\mathbb R}|x|^{-\beta}e^{2\pi(1-\beta)\varphi_0(x)}\,dx=1.
\end{equation}
These results describe the asymptotic profile of $u_\varepsilon$ near the blow-up point.
\end{proof}

Next, we establish the following lemmas to analyze the asymptotic behavior of $u_{\varepsilon}$ away from the blow-up point.
\begin{lemma}\label{lem3.3} Set $u_{\varepsilon}^A=\min \left\{u_{\varepsilon}, \frac{c_{\varepsilon}}{A}\right\}$. For any $A>1$, there holds
\begin{equation}\label{eq-uA}
\limsup _{\varepsilon \rightarrow 0}\big\|(-\Delta)^{\frac{1}{4}} u_{\varepsilon}^A\big\|_2^2 \leq \frac{1}{A}.
\end{equation}
\end{lemma}
\begin{proof}
Let $\tilde{u}_{\varepsilon}$ be the harmonic extension of $u_{\varepsilon}$ to $\mathbb{R}_{+}^2=\mathbb{R} \times(0,+\infty)$, given by the Poisson integral $$\tilde{u}_\varepsilon(x, y):=\frac{1}{\pi} \int_{\mathbb{R}} \frac{y u_\varepsilon(\xi)}{y^2+(x-\xi)^2} d\xi, \quad y>0 .$$
As in the proof of Lemma~3.1 in \cite{C-W-Z-ANS}, we have
$$1+\alpha\left\|u_{\varepsilon}\right\|_2^2=\big\|(-\Delta)^{\frac{1}{4}} u_{\varepsilon}\big\|_2^2=\left\|\nabla \tilde{u}_{\varepsilon}\right\|_2^2$$
and
$$\big\|(-\Delta)^{\frac{1}{4}} u_{\varepsilon}\big\|_2^2=\int_I u_{\varepsilon}(-\Delta)^{\frac{1}{2}} u_{\varepsilon} \mathrm{d} x
=\int_I u_{\varepsilon}\left(\frac{u_{\varepsilon}}{\lambda_{\varepsilon}|x|^\beta} e^{(\pi(1-\beta)-\varepsilon) u_{\varepsilon}^2}+\alpha u_{\varepsilon}\right) dx.$$	
Set $\bar{u}_{\varepsilon}^A:=\min \left\{\tilde{u}_{\varepsilon}, \frac{c_{\varepsilon}}{A}\right\}$. Obviously, $\bar{u}_{\varepsilon}^A$ is a general extension of $u_{\varepsilon}^A$ on $\mathbb{R}_{+}^2$. Using {Dirichlet energy principle}, we have
$$\|(-\Delta)^{\frac{1}{4}} u_{\varepsilon}^A\|_2^2 \leq \int_{\mathbb{R}_{+}^2}\left|\nabla \bar{u}_{\varepsilon}^A\right|^2 dx dy.$$
Applying integration by parts and the harmonicity of $\tilde{u}_{\varepsilon}$, we have
$$\int_{\mathbb{R}_{+}^2}\left|\nabla \bar{u}_{\varepsilon}^A\right|^2 {d} x dy=\int_{\mathbb{R}_{+}^2} \nabla \bar{u}_{\varepsilon}^A \nabla \tilde{u}_{\varepsilon} d x d y=-\int_{\mathbb{R}} u_{\varepsilon}^A(x) \frac{\partial \tilde{u}_{\varepsilon}(x, 0)}{\partial y} d x=\int_{\mathbb{R}} u_{\varepsilon}^A(-\Delta)^{\frac{1}{2}} u_{\varepsilon} dx.$$
Set$$v_{\varepsilon}^A:=\left(u_{\varepsilon}-\frac{c_{\varepsilon}}{A}\right)^{+}=u_{\varepsilon}-u_{\varepsilon}^A.$$
By \eqref{eq-phi_0} and \eqref{eq-phi_0=1}, together with the change of variables $x=r_{\varepsilon}^{1/(1-\beta)}y$, we obtain
$$\begin{aligned}
\lim_{\varepsilon\to0}\int_{\mathbb R}v_{\varepsilon}^A(-\Delta)^{\frac{1}{2}}u_{\varepsilon}\,dx
&=\lim_{\varepsilon\to0}\int_{\mathbb R} v_{\varepsilon}^A
\left(\frac{u_{\varepsilon}}{\lambda_{\varepsilon}|x|^\beta}e^{(\pi(1-\beta)-\varepsilon)u_{\varepsilon}^2}+\alpha u_{\varepsilon}\right)\,dx\\
&\geq\lim_{R\to\infty}\lim_{\varepsilon\to0}\int_{-Rr_{\varepsilon}^{1/(1-\beta)}}^{Rr_{\varepsilon}^{1/(1-\beta)}}
\frac{v_{\varepsilon}^A(x)u_{\varepsilon}(x)}{\lambda_{\varepsilon}|x|^\beta}e^{(\pi(1-\beta)-\varepsilon)u_{\varepsilon}^2(x)}\,dx\\
&=\left(1-\frac1A\right)\lim_{R\to\infty}\lim_{\varepsilon\to0}\int_{-Rr_{\varepsilon}^{1/(1-\beta)}}^{Rr_{\varepsilon}^{1/(1-\beta)}}
\frac{c_{\varepsilon}u_{\varepsilon}(x)}{\lambda_{\varepsilon}|x|^\beta}e^{(\pi(1-\beta)-\varepsilon)u_{\varepsilon}^2(x)}\,dx\\
&=\left(1-\frac1A\right)\lim_{R\to\infty}\lim_{\varepsilon\to0}\int_{-R}^{R}\frac{u_{\varepsilon}(r_{\varepsilon}^{1/(1-\beta)}y)}{c_{\varepsilon}}
\frac{e^{(\pi(1-\beta)-\varepsilon)\left(u_{\varepsilon}^2(r_{\varepsilon}^{1/(1-\beta)}y)-c_{\varepsilon}^2\right)}}{|y|^\beta}\,dy\\
&=\left(1-\frac1A\right)\int_{\mathbb R}|y|^{-\beta}e^{2\pi(1-\beta)\varphi_0(y)}\,dy\\&=1-\frac1A,
\end{aligned}$$
where we used $r_{\varepsilon}^{-1/(1-\beta)}x_{\varepsilon}\to0$ and
$\frac{v_{\varepsilon}^A(r_{\varepsilon}^{1/(1-\beta)}y)}{c_{\varepsilon}}\to1-\frac1A\text{ locally uniformly in }\mathbb R.$

Since $\left\|u_{\varepsilon}\right\|_{\frac{1}{2}, \alpha}^2=1$ and $u_{\varepsilon}\to0$ in $L^2(I)$, we get that
$$\lim _{\varepsilon \rightarrow 0} \int_{\mathbb{R}}\big(v_{\varepsilon}^A(-\Delta)^{\frac{1}{2}} u_{\varepsilon}+u_{\varepsilon}^A(-\Delta)^{\frac{1}{2}} u_{\varepsilon}\big) {d} x=\lim _{\varepsilon \rightarrow 0} \int_{\mathbb{R}} u_{\varepsilon}(-\Delta)^{\frac{1}{2}} u_{\varepsilon} {d} x=1+\lim _{\varepsilon \rightarrow 0} \alpha\left\|u_{\varepsilon}\right\|_2^2=1 .$$
Combining the above estimates, we derive that
$$\lim_{\varepsilon\to0}\int_{\mathbb{R}} u_{\varepsilon}^A(-\Delta)^{\frac{1}{2}} u_{\varepsilon} \mathrm{d} x \leq \frac{1}{A},$$
which implies the desired inequality \eqref{eq-uA}.
\end{proof}
\begin{lemma}\label{lem3.4} For any $0<\beta<1$, we have
$$\lim _{\varepsilon \rightarrow 0} \int_I \frac{e^{(\pi(1-\beta)-\varepsilon) u_{\varepsilon}^2}}{|x|^\beta} dx=\limsup _{\varepsilon \rightarrow 0} \frac{\lambda_{\varepsilon}}{c_{\varepsilon}^2}+\int_I|x|^{-\beta}\,dx. $$
Moreover,
$$\lim _{\varepsilon \rightarrow 0} \frac{c_{\varepsilon}}{\lambda_{\varepsilon}}=0 .$$
\end{lemma}
\begin{proof}We split the above integral into two parts
$$\int_I \frac{e^{(\pi(1-\beta)-\varepsilon) u_{\varepsilon}^2}}{|x|^\beta} dx=\int_{I \cap\left\{u_{\varepsilon} \leq \frac{c_{\varepsilon}}{A}\right\}} \frac{e^{(\pi(1-\beta)-\varepsilon) u_{\varepsilon}^2}}{|x|^\beta} dx+\int_{I \cap\left\{u_{\varepsilon}>\frac{c_{\varepsilon}}{A}\right\}} \frac{e^{(\pi(1-\beta)-\varepsilon) u_{\varepsilon}^2}}{|x|^\beta} dx=: I_1+I_2.$$
For $I_1$, fix $A>1$ and choose $1<p<A$. By Lemma~\ref{lem3.3}, we have
$$\limsup_{\varepsilon\to0}p(\pi(1-\beta)-\varepsilon)\|(-\Delta)^{\frac{1}{4}}u_{\varepsilon}^A\|_2^2\leq\frac{p\pi(1-\beta)}{A}<\pi(1-\beta).$$
Thus, the singular fractional Trudinger-Moser inequality yields
$$\int_I \frac{\exp \Big((\pi(1-\beta)-\varepsilon)\|(-\Delta)^{\frac{1}{4}}u_{\varepsilon}^A\|_2^2 \cdot p \frac{\left(u_{\varepsilon}^A\right)^2}{\|(-\Delta)^{\frac{1}{4}}u_{\varepsilon}^A\|_2^2}\Big) }{|x|^\beta} dx \leq C$$
for all sufficiently small $\varepsilon.$ Using  Vitali convergence theorem, we have
\begin{equation}\label{eq-I1}
\lim _{\varepsilon \rightarrow 0} I_1=\int_{I}\frac{e^{\pi(1-\beta) u_0^2}}{|x|^\beta} dx=\int_I\frac{1}{|x|^\beta}\,dx.
\end{equation}
For $I_2$, using the definition of $\lambda_\varepsilon$, we get
\begin{equation*}
I_2\leq\frac{A^2}{c_\varepsilon^2}\int_{I\cap\{u_\varepsilon>c_\varepsilon/A\}}\frac{u_\varepsilon^2
e^{(\pi(1-\beta)-\varepsilon)u_\varepsilon^2}}{|x|^\beta}\,dx\leq\frac{A^2\lambda_\varepsilon}{c_\varepsilon^2}.
\end{equation*}
Taking limits in the above inequality and then letting $A\to1$, we obtain that
\begin{equation}\label{eq-I2}
\lim _{\varepsilon \rightarrow 0} I_2 \leqslant \limsup _{\varepsilon \rightarrow 0} \frac{\lambda_{\varepsilon}}{c_{\varepsilon}^2}.
\end{equation}
Combining the estimation of  \eqref{eq-I1} and \eqref{eq-I2}, we derive that
\begin{equation}\label{eq-sup}
\lim\limits _{\varepsilon \rightarrow 0} \int_I \frac{e^{(\pi(1-\beta)-\varepsilon) u_{\varepsilon}^2}}{|x|^\beta} dx \leq\int_I\frac{1}{|x|^\beta}\,dx+\limsup \limits _{\varepsilon \rightarrow 0} \frac{\lambda_{\varepsilon}}{c_{\varepsilon}^2}.
\end{equation}
Meanwhile, for every fixed $L>0$, using the change of variables $x=r_\varepsilon^{1/(1-\beta)}y$ and $\varphi_\varepsilon\to\varphi_0$ in $C^0_{\mathrm{loc}}(\mathbb R)$, we obtain
$$\lim_{\varepsilon\to0}\frac{c_\varepsilon^2}{\lambda_\varepsilon}\int_{B_{Lr_\varepsilon^{1/(1-\beta)}}(0)}
\frac{e^{(\pi(1-\beta)-\varepsilon)u_\varepsilon^2}}{|x|^\beta}\,dx=\int_{-L}^{L}|y|^{-\beta}e^{2\pi(1-\beta)\varphi_0(y)}\,dy.$$
Since $e^{(\pi(1-\beta)-\varepsilon)u_\varepsilon^2}\geq1$, we obtain
$$\begin{aligned}
\lim _{\varepsilon \rightarrow 0} \int_I \frac{e^{(\pi(1-\beta)-\varepsilon) u_{\varepsilon}^2}}{|x|^\beta} dx
&\geq\limsup_{\varepsilon\to0}\left(\int_{B_{Lr_\varepsilon^{1/(1-\beta)}}(0)}\frac{e^{(\pi(1-\beta)-\varepsilon)u_\varepsilon^2}}{|x|^\beta}\,dx
+\int_{I\setminus B_{Lr_\varepsilon^{1/(1-\beta)}}(0)}\frac{1}{|x|^\beta}\,dx\right)\\
&=\left(\int_{-L}^{L}|y|^{-\beta}e^{2\pi(1-\beta)\varphi_0(y)}\,dy\right)\limsup_{\varepsilon\to0}\frac{\lambda_\varepsilon}{c_\varepsilon^2}+\int_I\frac{1}{|x|^\beta}\,dx.
\end{aligned}$$
Letting $L\to\infty$, we deduce from \eqref{eq-phi_0=1} and \eqref{eq-sup} that
$$\lim_{\varepsilon\to0}\int_I\frac{e^{(\pi(1-\beta)-\varepsilon)u_\varepsilon^2}}{|x|^\beta}\,dx
=\limsup_{\varepsilon\to0}\frac{\lambda_\varepsilon}{c_\varepsilon^2}+\int_I\frac{1}{|x|^\beta}\,dx.$$
Finally, using the fact that
$$\lim_{\varepsilon\to0}\int_I\frac{e^{(\pi(1-\beta)-\varepsilon)u_\varepsilon^2}}{|x|^\beta}\,dx>\int_I\frac{1}{|x|^\beta}\,dx,$$
we have
$\limsup\limits _{\varepsilon \rightarrow 0} \frac{\lambda_{\varepsilon}}{c_{\varepsilon}^2}>0$
which leads to $\lim\limits_{\varepsilon \rightarrow 0} \frac{c_{\varepsilon}}{\lambda_{\varepsilon}}=0$.
\end{proof}
\begin{lemma}\label{lem3.5}
Set $f_{\varepsilon}:=\frac{c_{\varepsilon}}{\lambda_{\varepsilon}|x|^\beta} u_{\varepsilon} e^{(\pi(1-\beta)-\varepsilon) u_{\varepsilon}^2}$. Then, for any $\phi \in C(\bar{I})$,
$$\lim _{\varepsilon \rightarrow 0} \int_I f_{\varepsilon} \phi \mathrm{d} x=\phi(0) .$$
\end{lemma}
\begin{proof} We decompose $I$ into three  parts as follows
$$J_1\cup J_2\cup J_3=:\left[\left\{u_{\varepsilon}>\frac{c_{\varepsilon}}{A}\right\} \backslash\left(-R r_{\varepsilon}^{\frac{1}{1-\beta}}, R r_{\varepsilon}^{\frac{1}{1-\beta}}\right)\right] \bigcup\left(-R r_{\varepsilon}^{\frac{1}{1-\beta}}, R r_{\varepsilon}^{\frac{1}{1-\beta}}\right) \bigcup\left\{u_{\varepsilon} \leqslant \frac{c_{\varepsilon}}{A}\right\}.$$
Using $\varphi_\varepsilon\to\varphi_0$ locally uniformly in $\mathbb R$ and the change of variables $x=r_\varepsilon^{1/(1-\beta)}y$,
we get that
\begin{equation}\label{eq-feps}\begin{aligned}
&\lim_{R\to\infty}\lim_{\varepsilon\to0}\int_{-Rr_\varepsilon^{1/(1-\beta)}}^{Rr_\varepsilon^{1/(1-\beta)}}
\frac{u_\varepsilon^2(x)}{\lambda_\varepsilon|x|^\beta}e^{(\pi(1-\beta)-\varepsilon)u_\varepsilon^2(x)}\,dx\\
&=\lim_{R\to\infty}\lim_{\varepsilon\to0}\int_{-R}^{R}\frac{r_\varepsilon u_\varepsilon^2(r_\varepsilon^{1/(1-\beta)}y)}
{\lambda_\varepsilon|y|^\beta}e^{(\pi(1-\beta)-\varepsilon)u_\varepsilon^2(r_\varepsilon^{1/(1-\beta)}y)}\,dy\\
&=\lim_{R\to\infty}\lim_{\varepsilon\to0}\int_{-R}^{R}\frac{u_\varepsilon^2(r_\varepsilon^{1/(1-\beta)}y)}{c_\varepsilon^2|y|^\beta}
e^{(\pi(1-\beta)-\varepsilon)(u_\varepsilon^2(r_\varepsilon^{1/(1-\beta)}y)-c_\varepsilon^2)}\,dy\\
&=\lim_{R\to\infty}\int_{-R}^{R}|y|^{-\beta}e^{2\pi(1-\beta)\varphi_0(y)}\,dy=1,
\end{aligned}\end{equation}
where the last equality follows from \eqref{eq-phi_0=1}.

Now, applying \eqref{eq-feps}, we can estimate the integral on $J_1$:
\begin{equation}\label{eq-J1}\begin{aligned}
&\lim_{R\to\infty}\limsup_{\varepsilon\to0}\left|\int_{J_1}f_\varepsilon\phi\,dx\right|\\
&\quad\leq A\|\phi\|_{L^\infty(I)}\lim_{R\to\infty}\limsup_{\varepsilon\to0}\int_{J_1}
\frac{u_\varepsilon^2 e^{(\pi(1-\beta)-\varepsilon)u_\varepsilon^2}}{\lambda_\varepsilon|x|^\beta}\,dx\\
&\quad\leq A\|\phi\|_{L^\infty(I)}\left(1-\lim_{R\to\infty}\lim_{\varepsilon\to0}\int_{-Rr_\varepsilon^{1/(1-\beta)}}^
{Rr_\varepsilon^{1/(1-\beta)}}\frac{u_\varepsilon^2e^{(\pi(1-\beta)-\varepsilon)u_\varepsilon^2}}
{\lambda_\varepsilon|x|^\beta}\,dx\right)\\&\quad=0.
\end{aligned}\end{equation}
For the integral on $J_2$, the same change of variables $x=r_\varepsilon^{1/(1-\beta)}y$ gives
\begin{equation}\label{eq-J2}\begin{aligned}
&\lim_{R\to\infty}\lim_{\varepsilon\to0}\int_{-Rr_\varepsilon^{1/(1-\beta)}}^{Rr_\varepsilon^{1/(1-\beta)}}f_\varepsilon(x)\phi(x)\,dx\\
&=\lim_{R\to\infty}\lim_{\varepsilon\to0}\int_{-R}^{R}\frac{u_\varepsilon(r_\varepsilon^{1/(1-\beta)}y)}{c_\varepsilon|y|^\beta}
\phi(r_\varepsilon^{1/(1-\beta)}y)e^{(\pi(1-\beta)-\varepsilon)	(u_\varepsilon^2(r_\varepsilon^{1/(1-\beta)}y)-c_\varepsilon^2)}\,dy\\
&=\phi(0)\lim_{R\to\infty}\int_{-R}^{R}|y|^{-\beta}e^{2\pi(1-\beta)\varphi_0(y)}\,dy=\phi(0).	
\end{aligned}\end{equation}
For the integral on $J_3$, choose $1<q<A$ with $\frac1q+\frac1{q'}=1$.
Applying H\"older's inequality together with Lemmas~\ref{lem3.3} and~\ref{lem3.4}, we obtain
\begin{equation}\label{eq-J3}\begin{aligned}
\left|\int_{J_3}f_\varepsilon\phi\,dx\right|
&\leq\frac{c_\varepsilon}{\lambda_\varepsilon}\|\phi\|_{L^\infty(I)}\int_I\frac{u_\varepsilon^A
e^{(\pi(1-\beta)-\varepsilon)(u_\varepsilon^A)^2}}{|x|^\beta}\,dx\\
&\leq\frac{c_\varepsilon}{\lambda_\varepsilon}\|\phi\|_{L^\infty(I)}
\left(\int_I\frac{e^{q(\pi(1-\beta)-\varepsilon)(u_\varepsilon^A)^2}}{|x|^\beta}\,dx\right)^{1/q}
\left(\int_I\frac{(u_\varepsilon^A)^{q'}}{|x|^\beta}\,dx\right)^{1/q'}\\
&\leq C\frac{c_\varepsilon}{\lambda_\varepsilon}\|\phi\|_{L^\infty(I)}\to0.
\end{aligned}\end{equation}
Combining \eqref{eq-J1}, \eqref{eq-J2}, and \eqref{eq-J3}, we complete the proof of Lemma~\ref{lem3.5}.
\end{proof}
Now, we present two lemmas describing the asymptotic behavior of $u_\varepsilon$ far from the origin.

\begin{lemma}\label{lem3.6}
As $\varepsilon\to0$, we have $z_\varepsilon:=c_\varepsilon u_\varepsilon-G_0\to0$ in
$L^\infty_{\mathrm{loc}}(\overline I\setminus\{0\})\cap L^1(I)$, where $G_0(y)=G_x(y)|_{x=0}$ and
$G_x(y)=-\frac1\pi\ln|x-y|+A+g_x(y)$ is the Green's function of $\bigl((-\Delta)^{\frac12}-\alpha\bigr)$ on $I$ with singularity at $x$,
which satisfies
\begin{equation*}\begin{cases}
(-\Delta)^{\frac12}G_x(y)-\alpha G_x(y)=\delta_x& \text{in }I,\\G_x(y)=0 & \text{in }\mathbb R\setminus I.
\end{cases}\end{equation*}
\end{lemma}
\begin{proof}
We note that the Green kernel satisfies $G_x(y)=G_y(x)$ and $\sup_{x\in I}\Vert{}G_x\Vert{}_{L^q(I)}\le C_q$ for every $1\le q<\infty$, which will be needed in the sequel.
By the Euler-Lagrange equation \eqref{eq-EL}, $c_\varepsilon u_\varepsilon$ satisfies
$\bigl((-\Delta)^{\frac12}-\alpha\bigr)(c_\varepsilon u_\varepsilon)=f_\varepsilon$.
Taking $\phi\equiv1$ in Lemma~\ref{lem3.5}, we obtain that $\|f_\varepsilon\|_{L^1(I)}\to1$ as $\varepsilon\to 0$.
By the fractional Trudinger-Moser inequality, we deduce that
$\|u_\varepsilon e^{(\pi(1-\beta)-\varepsilon)u_\varepsilon^2}\|_{L^p(I)}\le C$ for some $1<p<1/(1-\beta)$.
For fixed $0<\rho<\operatorname{dist}(0,\partial I)$, set $E_\rho=I\setminus(-\rho,\rho)$.
It follows from Lemma~\ref{lem3.4} that
$$\|f_\varepsilon\|_{L^p(E_\rho)}\le \rho^{-\beta}\frac{c_\varepsilon}{\lambda_\varepsilon}\big\|u_\varepsilon
e^{(\pi(1-\beta)-\varepsilon)u_\varepsilon^2}\big\|_{L^p(I)}\le C_\rho\frac{c_\varepsilon}{\lambda_\varepsilon}\to0.$$
By Green's representation formula, we have
$c_\varepsilon u_\varepsilon(x) =\int_I G_x(y)f_\varepsilon(y)\,dy$.
Splitting the domain of integration into $(-\rho/2,\rho/2)$ and $E_{\rho/2}$ and applying Hölder's inequality, we obtain
$$\begin{aligned}
\|u_\varepsilon\|_{L^\infty(E_\rho)}
&\le \frac1{c_\varepsilon}\left(C_\rho \|f_\varepsilon\|_{L^1(I)}+\sup_{x\in E_\rho}\|G_x\|_{L^{p/(p-1)}(I)}\|f_\varepsilon\|_{L^p(E_{\rho/2})}\right)\\
&\le \frac1{c_\varepsilon}\left(C_\rho \|f_\varepsilon\|_{L^1(I)}+C\|f_\varepsilon\|_{L^p(E_{\rho/2})}\right)\le \frac{C_\rho}{c_\varepsilon}\to0.
\end{aligned}$$
Hence, by the definition of $f_\varepsilon$ and Lemma~\ref{lem3.4}, we have $f_\varepsilon \to 0$ in $L^\infty(E_\rho)$ as $\varepsilon\to 0$.

To estimate $z_\varepsilon$, we write
\begin{equation}\label{eq-z}\begin{aligned}
|z_\varepsilon(x)|&=\left|\int_I G_x(y)f_\varepsilon(y)\,dy-G_0(x)\right|\\
&\le \int_I|G_x(y)-G_0(x)|f_\varepsilon(y)\,dy+\left|\|f_\varepsilon\|_{L^1(I)}-1\right||G_0(x)|.
\end{aligned}\end{equation}
Fix $0<\sigma<\operatorname{dist}(0,\partial I)$. For $|x|\ge\sigma$ and $|y|<\sigma/2$, we obtain
$$\begin{aligned}
|G_x(y)-G_0(x)|
&=\left|\frac1\pi\ln\frac{|x|}{|x-y|}+g_x(y)-g_x(0)\right|\\
&\le \frac1\pi\left|\ln\left|1-\frac yx\right|\right|+|g_x(y)-g_x(0)|\\
&\le \frac{2|y|}{\pi|x|}+C_\sigma|y|^\gamma,
\end{aligned}$$
where $g_x\in C^\gamma$ for some $\gamma\in(0,1)$. Then, for any $0<\delta<\sigma/2$ and $|x|\ge\sigma$, we can write
$$\begin{aligned}
|z_\varepsilon(x)|
&\le \int_{-\delta}^{\delta}|G_x(y)-G_0(x)|f_\varepsilon(y)\,dy+\int_{E_\delta}|G_x(y)-G_0(x)|f_\varepsilon(y)\,dy+
\left|\|f_\varepsilon\|_{L^1(I)}-1\right||G_0(x)|\\
&\le \left(\frac{2\delta}{\pi\sigma}+C_\sigma\delta^\gamma\right)\|f_\varepsilon\|_{L^1((-\delta,\delta))}
+\left(\|G_x\|_{L^1(I)}+|I|\,|G_0(x)|\right)\|f_\varepsilon\|_{L^\infty(E_\delta)}\\
&\quad+\left|\|f_\varepsilon\|_{L^1(I)}-1\right||G_0(x)|\\
&\le \left(\frac{2\delta}{\pi\sigma}+C_\sigma\delta^\gamma\right)\|f_\varepsilon\|_{L^1(I)}+C_\sigma\|f_\varepsilon\|_{L^\infty(E_\delta)}
+C_\sigma\left|\|f_\varepsilon\|_{L^1(I)}-1\right|.
\end{aligned}$$
Taking $\varepsilon\to0$ gives
$\limsup_{\varepsilon\to0} \|z_\varepsilon\|_{L^\infty(E_\sigma)} \le 2\delta/(\pi\sigma)+C_\sigma\delta^\gamma$.
Since $\delta$ can be arbitrarily small, we conclude that $z_\varepsilon\to0$ in $L^\infty_{\mathrm{loc}}(\overline I\setminus\{0\})$.
	
Now, we show that $\|z_\varepsilon\|_{L^1(I)}\to0$. Since convergence away from the origin has already been established, it remains to control the integral over $(-\delta,\delta)$. By \eqref{eq-z} and Cauchy-Schwarz's inequality,
$$\begin{aligned}
\int_{-\delta}^{\delta}|z_\varepsilon(x)|\,dx
&\le \int_I f_\varepsilon(y)\int_{-\delta}^{\delta}|G_y(x)-G_0(x)|\,dx\,dy+\left|\|f_\varepsilon\|_{L^1(I)}-1\right|
\int_{-\delta}^{\delta}|G_0(x)|\,dx\\
&\le (2\delta)^{1/2}\int_I f_\varepsilon(y)\left(\|G_y\|_{L^2(I)}+\|G_0\|_{L^2(I)}\right)\,dy
+(2\delta)^{1/2}\left|\|f_\varepsilon\|_{L^1(I)}-1\right|\|G_0\|_{L^2(I)}\\
&\le C\delta^{1/2}\left(\|f_\varepsilon\|_{L^1(I)}+\left|\|f_\varepsilon\|_{L^1(I)}-1\right|\right).
\end{aligned}$$
Sending $\delta\to0$, we conclude that $\|z_\varepsilon\|_{L^1(I)}\to0$ as $\varepsilon\to0$, which completes the proof.
\end{proof}

Since $\widetilde u_\varepsilon$ is the harmonic extension of $u_\varepsilon$, with the help of Lemma~\ref{lem3.6},
we obtain the following asymptotic behavior.

\begin{lemma}\label{lem3.7}
As $\varepsilon\to0$, we have $c_\varepsilon\widetilde u_\varepsilon\to\widetilde G$
in $C^0_{\mathrm{loc}} (\overline{\mathbb R_+^2}\setminus\{(0,0)\}) \cap C^1_{\mathrm{loc}}(\mathbb R_+^2)$,
where $\widetilde G$ is the Poisson extension of $G_0$. Moreover,
\begin{equation*}
\widetilde G(x,y)=-\frac1{2\pi}\ln(x^2+y^2)+A+h(x,y),
\end{equation*}
where $h$ is continuous at $(0,0)$ and $h(0,0)=0$.
\end{lemma}

\begin{proof}
Set $\widetilde z_\varepsilon:=c_\varepsilon\widetilde u_\varepsilon-\widetilde G$.
Then $\widetilde z_\varepsilon$ is the Poisson extension of $z_\varepsilon$.
For fixed $0<\delta<\operatorname{dist}(0,\partial I)$, set $E_\delta=I\setminus(-\delta,\delta)$.
We split
$$\widetilde z_\varepsilon(x,y)=\frac1\pi\int_{E_\delta}
\frac{y z_\varepsilon(\xi)}{(x-\xi)^2+y^2}\,d\xi+\frac1\pi\int_{-\delta}^{\delta}\frac{y z_\varepsilon(\xi)}{(x-\xi)^2+y^2}\,d\xi.$$
By Lemma~\ref{lem3.6}, we have
$$\left|\frac1\pi\int_{E_\delta}\frac{y z_\varepsilon(\xi)}{(x-\xi)^2+y^2}\,d\xi\right|\le \frac1\pi\|z_\varepsilon\|_{L^\infty(E_\delta)}
\int_{\mathbb R}\frac{y}{(x-\xi)^2+y^2}\,d\xi=\|z_\varepsilon\|_{L^\infty(E_\delta)}\to0.$$
Moreover, for $(x,y)\in\mathbb R_+^2\setminus B_{2\delta}(0,0)$ and $|\xi|<\delta$, we have
$\sqrt{(x-\xi)^2+y^2} \ge\sqrt{x^2+y^2}-|\xi|\ge\delta$.
Hence,
$$\left|\frac1\pi\int_{-\delta}^{\delta}\frac{y z_\varepsilon(\xi)}{(x-\xi)^2+y^2}\,d\xi\right|\le \frac1\pi\int_{-\delta}^{\delta}
\frac{|z_\varepsilon(\xi)|}{\sqrt{(x-\xi)^2+y^2}}\,d\xi\le \frac1{\pi\delta}\|z_\varepsilon\|_{L^1(I)}\to0.$$
Since $\delta$ can be arbitrarily small, the preceding estimates and Lemma~\ref{lem3.6} yield
$\widetilde z_\varepsilon\to0$ in $C^0_{\mathrm{loc}}(\overline{\mathbb R_+^2}\setminus\{(0,0)\})$.
As $\widetilde z_\varepsilon$ is harmonic in $\mathbb R_+^2$, we obtain
$\widetilde z_\varepsilon\to0$ in $C^1_{\mathrm{loc}}(\mathbb R_+^2)$.
\end{proof}

\section{Upper-bound estimate for critical case}\label{4}
In this section, we employ capacity estimates to derive an explicit upper bound
for the critical functional when $u_{\varepsilon}$ is a concentrating sequence.
\begin{lemma}\label{lem4.1}
Suppose that $c_{\varepsilon} \rightarrow +\infty$, then there holds
$$\sup_{u \in W_0^{\frac{1}{2},2}(I), \| u\|_{\frac{1}{2}, \alpha}^2\leq 1} \int_I \frac{e^{\pi(1-\beta) u^2}}{|x|^\beta} dx
\leq \int_I\frac{dx}{|x|^\beta} +K_\beta e^{\pi(1-\beta)A},$$
where $A$ is the constant in Lemma \ref{lem3.6} and
$$ K_\beta=\pi\exp\left(-\frac{2}{\pi (1-\beta)} \int_0^{\frac{\pi (1-\beta)}{2}}\ln(\sin t)\,dt\right).$$
\end{lemma}

\begin{proof}
Given a sufficiently large $L>0$ and a sufficiently small $\delta>0$, set
$$a_{\varepsilon}:=\inf _{B_{Lr_{\varepsilon}^{\frac{1}{1-\beta}}} \cap {\mathbb{R}}_{+}^2} \tilde{u}_{\varepsilon}, \quad
b_{\varepsilon}:=\sup _{\partial B_\delta \cap {\mathbb{R}}_{+}^2} \tilde{u}_{\varepsilon}, \quad
v_{\varepsilon}:=\left(\tilde{u}_{\varepsilon} \wedge a_{\varepsilon}\right) \vee b_{\varepsilon} .$$
Since $\left\|\nabla \tilde{u}_{\varepsilon}\right\|_2^2-\alpha\left\|u_{\varepsilon}\right\|_2^2=1$, we have
\begin{equation}\label{eq-key}
\int_{\Big(B_\delta \backslash B_{Lr_{\varepsilon}^{\frac{1}{1-\beta}}}\Big) \cap \mathbb{R}_{+}^2}\left|\nabla \tilde{u}_{\varepsilon}\right|^2 dx dy=1+\alpha\left\|u_{\varepsilon}\right\|_2^2-\Big(\int_{\mathbb{R}_{+}^2 \cap B_{L{r_{\varepsilon}^{\frac{1}{1-\beta}}}}}+\int_{\mathbb{R}_{+}^2 \backslash B_\delta}\Big)
\left|\nabla \tilde{u}_{\varepsilon}\right|^2 dxdy .
\end{equation}
The left-hand side is no less than
\begin{equation}\begin{split}\label{eq-keyleft}
&\inf_{\substack{\tilde{u}|_{\mathbb{R}_{+}^2\cap B_{Lr_{\varepsilon}^{\frac{1}{1-\beta}}}}=a_\varepsilon \\ \tilde{u}|_{\mathbb{R}_{+}^2\cap \partial B_{\delta}=b_\varepsilon}}}\int_{\Big(B_\delta \backslash B_{Lr_{\varepsilon}^{\frac{1}{1-\beta}}}\Big) \cap \mathbb{R}_{+}^2}\left|\nabla \tilde{u}\right|^2 dx dy\\
&\quad=\int_{\Big(B_\delta \backslash B_{Lr_{\varepsilon}^{\frac{1}{1-\beta}}}\Big) \cap \mathbb{R}_{+}^2}\left|\nabla \tilde{\Phi}_{\varepsilon}\right|^2 dx dy=\pi\frac{(b_{\varepsilon}-a_{\varepsilon})^2}{\ln\delta-\ln(L r_{\varepsilon}^{\frac{1}{1-\beta}})},
\end{split}\end{equation}
where
$$\tilde{\Phi}_{\varepsilon}=\frac{b_{\varepsilon}-a_{\varepsilon}}{\ln \delta-\ln \Big(L r_{\varepsilon}^{\frac{1}{1-\beta}}\Big)}
\frac{\ln \left|x^2+y^2\right|}{2}+\frac{a_{\varepsilon} \ln \delta-b_{\varepsilon} \ln\Big(L r_{\varepsilon}^{\frac{1}{1-\beta}}\Big)}{\ln \delta-\ln \Big(L r_{\varepsilon}^{\frac{1}{1-\beta}}\Big)}$$
is the solution of equations
$$\begin{cases}
\Delta \tilde{\Phi}_{\varepsilon}=0 & \text { in } \mathbb{R}_{+}^2 \cap\left(B_\delta \backslash B_{L r_{\varepsilon}^{\frac{1}{1-\beta}}}\right), \\
\tilde{\Phi}_{\varepsilon}=a_{\varepsilon} & \text { in } \mathbb{R}_{+}^2 \cap B_{L r_{\varepsilon}^{\frac{1}{1-\beta}}}, \\
\tilde{\Phi}_{\varepsilon}=b_{\varepsilon} & \text { in } \mathbb{R}_{+}^2 \cap \partial B_\delta ,\\
\frac{\partial \tilde{\Phi}_{\varepsilon}}{\partial y}=0 & \text { in } \partial \mathbb{R}_{+}^2 \cap\left(B_\delta \backslash B_{L r_{\varepsilon}^{\frac{1}{1-\beta}}}\right).
\end{cases}$$
Set $\rho=(1-\beta)\sin\frac{\pi (1-\beta)}{2}.$
By Proposition 2.9 in \cite{MM2019}, we have
$$a_{\varepsilon}=c_{\varepsilon}+\frac{-\frac{1}{\pi} \ln L+\frac{1}{\pi(1-\beta)}\ln \rho+O\left(L^{\beta-1}\right)+o(1)}{c_{\varepsilon}}.$$
From Lemma {\ref{lem3.7}} and the definition of $\tilde{G}(x, y)$, we easily deduce that
$$b_{\varepsilon}=\frac{-\frac{1}{\pi} \ln \delta+A+O(\delta)+o(1)}{c_{\varepsilon}}.$$
Next, we deal with the right-hand side of \eqref{eq-key}. In view of { $\varphi_\varepsilon(x)\to\varphi_0(x)$}, we obtain
\begin{equation}\label{eq-keyright1}\begin{split}
&\lim_{\varepsilon \rightarrow 0} c_{\varepsilon}^2 \int_{\mathbb{R}_{+}^2 \cap B_{Lr^{\frac{1}{1-\beta}}_{\varepsilon}}}\left|\nabla \tilde{u}_{\varepsilon}\right|^2 \mathrm{~d} x dy\\
&\quad=\int_{\partial B_L\cap\mathbb R_+^2}\widetilde\varphi_0\frac{\partial\widetilde\varphi_0}{\partial r}\,d\sigma
+\frac{1}{\pi(1-\beta)}\int_{-L}^L\frac{\varphi_0(x)e^{2\pi(1-\beta)\varphi_0(x)}}{|x|^\beta}\,dx\\
&\quad=	\frac1\pi\ln L-\frac1{\pi(1-\beta)}\ln\frac{\rho^2}{1-\beta}+\frac{2}{\pi^2(1-\beta)^2}\int_0^{\pi(1-\beta)/2}\ln(\sin t)\,dt+O(L^{\beta-1}\ln L)\\
&\quad=\frac1\pi\ln L+\frac1{\pi(1-\beta)}\ln\frac{\pi(1-\beta)}{\rho^2K_\beta}+O(L^{\beta-1}\ln L).
\end{split}\end{equation}
For $\int_{\mathbb{R}_{+}^2 \backslash B_\delta}\left|\nabla \tilde{u}_{\varepsilon}\right|^2 {d} x{d} y$, we have
\begin{equation}\label{eq-keyright2}\begin{aligned}
&\liminf_{\varepsilon \rightarrow 0} \; c_{\varepsilon}^2 \int_{\mathbb{R}_{+}^2 \setminus B_\delta}|\nabla \tilde{u}_{\varepsilon}|^2 \, dx\,dy\\
&\quad\geq \int_{\mathbb{R}_{+}^2 \setminus B_\delta}|\nabla \tilde{G}|^2\,dx\,dy \\
&\quad= \int_{\mathbb{R}_{+}^2 \setminus \partial B_\delta}-\frac{\partial \tilde{G}}{\partial n}\tilde{G}\,d\sigma+\int_{(\mathbb{R}\times\{0\})\setminus B_\delta}-\frac{\partial \tilde{G}(x,0)}{\partial y}G(x)\,dx \\
&\quad=-\frac{\ln \delta}{\pi}+A+O(\delta \ln \delta)+\alpha\|G(x)\|_{2}^2 .
\end{aligned}\end{equation}
Based on the previous equations \eqref{eq-key}, \eqref{eq-keyleft}, \eqref{eq-keyright1} and \eqref{eq-keyright2}, it can be concluded that
\begin{equation}\label{eq-core}\begin{split}
&\pi \frac{\big(a_{\varepsilon}-b_{\varepsilon}\big)^2}{\ln \delta-\ln \big(L r_{\varepsilon}^{\frac{1}{1-\beta}}\big)}-1\\
&\leq\frac{1}{c_{\varepsilon}^2}\Bigg(\frac{1}{\pi}\ln\frac{\delta}{L}-A-\frac1{\pi(1-\beta)}\ln\frac{\pi(1-\beta)}{\rho^2K_\beta}+O\Big(L^{\beta-1}\ln L+\delta \ln \delta\Big)\Bigg).
\end{split}\end{equation}
Using the estimates for $a_{\varepsilon}$ and $b_{\varepsilon}$ obtained above, we have
\begin{equation}\begin{split}\label{eq-coreup}
\pi(a_{\varepsilon}-b_{\varepsilon})^2&= \pi c_{\varepsilon}^2-2 \ln L+2 \ln \delta-2 \pi A+\frac{2}{1-\beta}\ln \rho\\
&\quad+O(\delta+L^{\beta-1})+o(1)+\frac{O(\ln ^2 \delta+\ln ^2 L)}{c_{\varepsilon}^2}.
\end{split}\end{equation}
Recalling the definition of $r_\varepsilon$ in Section~\ref{3}, we get
\begin{equation}\begin{split}\label{eq-coredown}
{\ln \delta-\ln \big(L r_{\varepsilon}^{\frac{1}{1-\beta}}\big)}=\ln \frac{\delta}{L}+\frac{1}{1-\beta}\ln \frac{c_{\varepsilon}^2}{\lambda_{\varepsilon}}+\frac{1}{1-\beta}\ln (\pi(1-\beta)-\varepsilon)+(\pi-\frac\varepsilon{1-\beta}) c_{\varepsilon}^2.
\end{split}\end{equation}
Combining the equations \eqref{eq-core}, \eqref{eq-coreup} with \eqref{eq-coredown}, it leads to
$$\begin{aligned}
& \pi c_{\varepsilon}^2-2 \ln L+2 \ln \delta-2 \pi A+\frac{2}{1-\beta}\ln \rho+O(\delta+L^{\beta-1})+o(1)+\frac{O(\ln ^2 \delta+\ln ^2 L)}{c_{\varepsilon}^2} \\
&\quad\leq\;\ln\frac{\delta}{L}+\frac{1}{1-\beta}\ln\frac{c_{\varepsilon}^{2}}{\lambda_{\varepsilon}}
+\frac{1}{1-\beta}\ln (\pi(1-\beta)-\varepsilon)+(\pi-\frac{\varepsilon}{1-\beta})c_{\varepsilon}^{2}\\
&\quad\quad+(\pi-\frac{\varepsilon}{1-\beta})\Bigg(\frac{1}{\pi}\ln\frac{\delta}{L}
-A-\frac1{\pi(1-\beta)}\ln\frac{\pi(1-\beta)}{\rho^2K_\beta}\Bigg)\\
&\quad\quad+O\!\left(L^{\beta-1}\ln L+\delta\ln\delta\right)+\frac{O\!\left(\ln^{2}\delta+\ln^{2}L+1\right)}{c_{\varepsilon}^{2}},
\end{aligned}$$
which implies that
$$\ln \frac{\lambda_{\varepsilon}}{c_{\varepsilon}^2} \leq\pi(1-\beta) A+ \ln K_\beta
+O\!\left(L^{\beta-1}\ln L+\delta\ln\delta\right)+o_{\varepsilon}(1).$$
Letting $\varepsilon\rightarrow 0$, $\delta\rightarrow0$ and $L\rightarrow\infty$ , we obtain
$$\limsup _{\varepsilon \rightarrow 0} \ln \frac{\lambda_{\varepsilon}}{c_{\varepsilon}^2}\leq \pi(1-\beta) A+\ln K_\beta.$$
With the help of Lemma {\ref{lem3.4}}, we complete the proof of Lemma {\ref{lem4.1}}.
\end{proof}

\begin{remark}
In the unweighted case $\beta=0$,  let
\[
I=\int_0^{\frac{\pi}{2}}\ln(\sin t)\,dt
=\int_0^{\frac{\pi}{2}}\ln(\cos t)\,dt.
\]
By the double-angle formula and symmetry, we obtain
\[
\begin{aligned}
2I
=\int_0^{\frac{\pi}{2}}\ln(\sin t\cos t)\,dt
=\int_0^{\frac{\pi}{2}}\ln(\sin 2t)\,dt-\frac{\pi}{2}\ln2
=\frac12\int_0^\pi\ln(\sin t)\,dt-\frac{\pi}{2}\ln 2=I-\frac{\pi}{2}\ln2.
\end{aligned}
\]
Hence, $I=-\frac{\pi}{2}\ln 2.$
This implies that $K_0=2\pi$. Consequently, the upper bound in Lemma~\ref{lem4.1} reduces to $|I|+2\pi e^{\pi A}$, which agrees with that obtained by Chen et al.~ \cite[Lemma~4.1]{C-W-Z-ANS}.

When $0<\beta<1$, the constant $K_\beta$ can be expressed in terms of the Clausen function of order two as
$K_\beta = 2\pi \exp\!\left(\frac{\operatorname{Cl}_2\left(\pi(1-\beta)\right)}{\pi(1-\beta)}\right).$
For more information on the Clausen function, we refer to Maximon~\cite[Sec.~8(b)]{Maximon}.

\end{remark}

Now, we give the proof of Theorem~\ref{thm1}.

\begin{proof}[Proof of Theorem~\ref{thm1}]
Let $u_0$ be as in \eqref{eq-U0}. If $c_\varepsilon$ is bounded, $u_0$ satisfies \eqref{eq-u*}.
If $c_\varepsilon \to +\infty$, Lemma {\ref{lem4.1}} gives a finite upper bound for the critical supremum.
In conclusion, we have
$$\sup _{u \in W_0^{\frac{1}{2}, 2}(I),\|u\|_{\frac{1}{2}, \alpha}^2 \leqslant 1} \int_I \frac{e^{\pi(1-\beta) u^2 }}{|x|^\beta}dx<+\infty.$$
This completes the proof of Theorem~\ref{thm1}.
\end{proof}

\section{Existence of the extremals}\label{5}
This section is devoted to constructing a suitable test function whose critical integral exceeds the previously established upper bound,
thereby ruling out blow-up.
\begin{lemma}\label{lem5.1}
There exists a sequence of function $\phi_\varepsilon\in W_0^{\frac12,2}(I)$ with $\|\phi_\varepsilon\|_{\frac12,\alpha}^2\leq1$ such that
$$\int_I\frac{e^{\pi(1-\beta)\phi_\varepsilon^2}}{|x|^\beta}\,dx>\int_I\frac{dx}{|x|^\beta}+K_\beta e^{\pi(1-\beta)A}$$
for sufficiently small $\varepsilon>0$.
\end{lemma}

\begin{proof}
Define $$\Gamma_{L \varepsilon}:=\left\{(x, y) \in \mathbb{R}_{+}^2: \tilde{G}(x, y)=\gamma_{L \varepsilon}:=\min _{\mathbb{R}_{+}^2 \cap \partial B_{L \varepsilon}} \tilde{G}\right\}$$
and $I_{L \varepsilon}:=\left\{(x, y) \in \mathbb{R}_{+}^2: \tilde{G}(x, y)>\gamma_{L \varepsilon}\right\}.$
The accurate formula of $\tilde{G}$ gives
\begin{equation}\label{eq-gamma}
\gamma_{L\varepsilon}=-\frac{\ln L \varepsilon}{\pi}+A+O\bigl(L\varepsilon\ln(L\varepsilon)\bigr).
\end{equation}
Let $$\Omega_{L\varepsilon}:=\left\{(x,y)\in\mathbb R_+^2:\widetilde\varphi_0\left(\frac{x}{\varepsilon},\frac{y}{\varepsilon}\right)
>-\frac1\pi\ln L+\frac1{\pi(1-\beta)}\ln\frac{\rho}{\pi(1-\beta)}\right\}.$$
By the bubble formula and the minimum principle, we have
$$B_{L\varepsilon/2}\cap\mathbb R_+^2
\subset\Omega_{L\varepsilon}
\subset B_{L\varepsilon}\cap\mathbb R_+^2
\subset I_{L\varepsilon}
\subset B_{2L\varepsilon}\cap\mathbb R_+^2$$
for sufficiently large $L$ and sufficiently small $L\varepsilon$.
Set $$\Psi_\varepsilon(x,y)=\begin{cases}
\displaystyle c+\frac{\widetilde\varphi_0(x/\varepsilon,y/\varepsilon)}c-\frac{B}{2\pi(1-\beta)c},
& (x,y)\in\Omega_{L\varepsilon},\\[3mm]\displaystyle\frac{\gamma_{L\varepsilon}}c,
& (x,y)\in I_{L\varepsilon}\setminus\Omega_{L\varepsilon},\\[3mm]\displaystyle\frac{\widetilde G(x,y)}c,
& (x,y)\in\mathbb R_+^2\setminus I_{L\varepsilon},
\end{cases}$$
where $c,B,L$ depend on $\varepsilon$ and will be determined below. Continuity on $\partial\Omega_{L\varepsilon}\cap\mathbb R_+^2$ requires
$$c-\frac{2(1-\beta)\ln L-2\ln\frac{\rho}{\pi(1-\beta)}+B}{2\pi(1-\beta)c}=\frac{\gamma_{L\varepsilon}}c.$$
By \eqref{eq-gamma}, we obtain
\begin{equation}\label{eq-Bc}
B=2\pi(1-\beta)c^2+2(1-\beta)\ln\varepsilon-2\pi(1-\beta)A+2\ln\frac{\rho}{\pi(1-\beta)}+O\bigl(L\varepsilon\ln(L\varepsilon)\bigr).
\end{equation}
The constant $c$ is chosen to ensure that
$\left\|\nabla \Psi_{\varepsilon}\right\|_{2}^{2}-\alpha\left\|\phi_{\varepsilon}\right\|_{2}^{2}=1$,
where $\phi_{\varepsilon}(x)=\Psi_{\varepsilon}(x, 0).$
Let $\tilde{\phi}_{\varepsilon}$ denote the harmonic extension of $\phi_{\varepsilon}$.
By the Dirichlet energy principle,
$\big\|\nabla \tilde{\phi}_{\varepsilon}\big\|_{2}^{2} \leq\left\|\nabla \Psi_{\varepsilon}\right\|_{2}^{2}.$
Consequently,
$$\left\|\phi_{\varepsilon}\right\|_{\frac{1}{2}, \alpha}^{2} \leq\left\|\nabla\Psi_{\varepsilon}\right\|_{2}^{2}-\alpha\left\|\phi_{\varepsilon}\right\|_{2}^{2}=1.$$
By the calculation in Section~\ref{4} and the definition of $\Omega_{L\varepsilon}$, we obtain
\begin{equation}\begin{split}\label{eq-Psi1}
\int_{\Omega_{L\varepsilon}}|\nabla\Psi_\varepsilon|^2\,dx\,dy=\frac1{c^2}\left(
\frac1\pi\ln L+\frac1{\pi(1-\beta)}\ln\frac{\pi^2(1-\beta)^2}{\rho^2K_\beta}+O(L^{\beta-1}\ln L)\right).
\end{split}\end{equation}
Similar to the calculation of Proposition 2.10 in \cite{MM2019}, we know that
\begin{equation}\begin{aligned}\label{eq-Psi2}
&\int_{\mathbb R_+^2\setminus I_{L\varepsilon}}|\nabla\Psi_\varepsilon|^2\,dx\,dy\\
&=\frac1{c^2}\int_{\mathbb R_+^2\setminus I_{L\varepsilon}}|\nabla\widetilde G|^2\,dx\,dy\\
&=\frac{1}{c^2}\int_{\mathbb{R}^2_+\cap\partial I_{L\varepsilon}}\frac{\partial\tilde{G}}{\partial\nu}\,\tilde{G}\,d\sigma
-\frac{1}{c^2}\int_{(\mathbb{R}\times\{0\})\setminus\overline{I}_{L\varepsilon}}\frac{\partial\tilde{G}}{\partial y}\,\tilde{G}\,dx\\
&=\frac1{c^2}\left(-\frac{\ln L \varepsilon}{\pi}+A+\alpha\|G\|_2^2+O\bigl(L\varepsilon\ln(L\varepsilon)\bigr)\right).
\end{aligned}\end{equation}
By substituting the expression of $ B$ in the equation \eqref{eq-Bc}, we get
\begin{equation}\begin{aligned}\label{eq-Phi}
&\int_I|\phi_\varepsilon|^2\,dx\\
&=\int_{\overline{\Omega_{L\varepsilon}}\cap I}\left|c+\frac{\varphi_0(x/\varepsilon)}c-\frac{B}{2\pi(1-\beta)c}\right|^2\,dx
+\frac{\gamma_{L\varepsilon}^2}{c^2}\int_{(\overline{I_{L\varepsilon}}\setminus\overline{\Omega_{L\varepsilon}})\cap I}dx
+\frac1{c^2}\int_{I\setminus\overline{I_{L\varepsilon}}}G^2\,dx\\
&=\frac1{c^2}\left(\int_I G^2\,dx+O\bigl(L\varepsilon\ln(L\varepsilon)\bigr)\right).
\end{aligned}\end{equation}
Combining equations \eqref{eq-Psi1}, \eqref{eq-Psi2}, \eqref{eq-Phi} with $\left\|\nabla\Psi_{\varepsilon}\right\|_{2}^{2}-\alpha\left\|\phi_{\varepsilon}\right\|_{2}^{2}=1$, it holds
\begin{equation}\begin{split}\label{eq-c}
c^2=-\frac1\pi\ln\varepsilon+A+\frac1{\pi(1-\beta)}\ln\frac{\pi^2(1-\beta)^2}{\rho^2K_\beta}+O(L^{\beta-1}\ln L)+O\bigl(L\varepsilon\ln(L\varepsilon)\bigr).
\end{split}\end{equation}
From equations \eqref{eq-Bc} and \eqref{eq-c}, we derive that
\begin{equation}\begin{split}\label{eq-B}
B=2\ln\frac{\pi(1-\beta)}{\rho K_\beta}+O(L^{\beta-1}\ln L)+O\bigl(L\varepsilon\ln(L\varepsilon)\bigr).
\end{split}\end{equation}
Let $L=|\ln\varepsilon|^{2/(1-\beta)}$. We have $c^2\sim|\ln\varepsilon|/\pi$ and
$$L^{\beta-1}\ln L+L\varepsilon\ln(L\varepsilon)+(L\varepsilon)^{1-\beta}=o(c^{-2}).$$
Together with \eqref{eq-c} and \eqref{eq-B}, applying the definition of  $\phi_{\varepsilon}$ and \eqref{eq-phi_0=1}, we obtain
$$\begin{aligned}
\int_{-L\varepsilon/2}^{L\varepsilon/2}\frac{e^{\pi(1-\beta)\phi_\varepsilon^2}}{|x|^\beta}\,dx
&\geq\varepsilon^{1-\beta}e^{\pi(1-\beta)c^2-B}\int_{-L/2}^{L/2}\frac{e^{2\pi(1-\beta)\varphi_0(x)}}{|x|^\beta}\,dx\\
&=\varepsilon^{1-\beta}e^{\pi(1-\beta)c^2-B}\bigl(1+O(L^{\beta-1})\bigr)\\
&=K_\beta e^{\pi(1-\beta)A}+O(L^{\beta-1}\ln L)+O\bigl(L\varepsilon\ln(L\varepsilon)\bigr).
\end{aligned}$$
On the other hand, since $e^t\geq1+t$ for $t\geq0$ and $\phi_\varepsilon=G/c$ on $I\setminus(-2L\varepsilon,2L\varepsilon)$,
we have
$$\begin{aligned}
\int_{I\setminus(-L\varepsilon/2,L\varepsilon/2)}\frac{e^{\pi(1-\beta)\phi_\varepsilon^2}}{|x|^\beta}\,dx
&\geq\int_{I\setminus(-L\varepsilon/2,L\varepsilon/2)}\frac{dx}{|x|^\beta}+\frac{\pi(1-\beta)}{c^2}
\int_{I\setminus(-2L\varepsilon,2L\varepsilon)}\frac{G^2}{|x|^\beta}\,dx\\
&=\int_I\frac{dx}{|x|^\beta}+\frac{\pi(1-\beta)}{c^2}\int_I\frac{G^2}{|x|^\beta}\,dx+o(c^{-2}),
\end{aligned}$$
where we used $(L\varepsilon)^{1-\beta}=o(c^{-2})$.
Combining the two estimates, we conclude that
\begin{equation}\begin{aligned}\label{eq-lowerbound}
\int_I\frac{e^{\pi(1-\beta)\phi_\varepsilon^2}}{|x|^\beta}\,dx
&\geq\int_I\frac{dx}{|x|^\beta}+K_\beta e^{\pi(1-\beta)A}+\frac{\pi(1-\beta)}{c^2}\int_I\frac{G^2}{|x|^\beta}\,dx+o(c^{-2})\\
&>\int_I\frac{dx}{|x|^\beta}+K_\beta e^{\pi(1-\beta)A}
\end{aligned}\end{equation}
for sufficiently small $\varepsilon$. This completes the proof.
\end{proof}

\begin{proof}[Proof of Theorem~\ref{thm2}]
Suppose that $c_\varepsilon \to +\infty$, Lemma \ref{lem4.1} gives
$$\sup_{u \in W_0^{\frac{1}{2},2}(I), \| u\|_{\frac{1}{2}, \alpha}^2\leq 1} \int_I \frac{e^{\pi(1-\beta) u^2}}{|x|^\beta} dx
\leq \int_I\frac{dx}{|x|^\beta} +K_\beta e^{\pi(1-\beta)A}.$$
This contradicts the strict lower bound \eqref{eq-lowerbound}. Hence $c_\varepsilon$ is bounded. By the bounded case treated in
Section~\ref{2}, the supremum is attained by some $u_0 \in W_0^{\frac12,2}(I)$ with $\|u_0\|_{\frac12,\alpha}^{2} = 1$.
This completes the proof of Theorem~\ref{thm2}.
\end{proof}

\end{document}